\UseRawInputEncoding
\documentclass[12pt,reqno]{amsart}

\usepackage{amsmath,amssymb,amsthm,mathrsfs}
\usepackage{graphicx}
\usepackage{fullpage}
\usepackage{palatino,mathpazo}
\usepackage{enumitem}
\usepackage{mathtools}

\numberwithin{equation}{section}

\newtheorem{theorem}{Theorem}[section]
\newtheorem{proposition}[theorem]{Proposition}
\newtheorem{lemma}[theorem]{Lemma}
\newtheorem{corollary}[theorem]{Corollary}

\newtheorem{remark}[theorem]{Remark}

\newcommand{\R}{\mathbb{R}}
\newcommand{\N}{\mathbb{N}}
\newcommand{\eps}{\varepsilon}
\newcommand{\dd}{\,\mathrm{d}}

\begin{document}

\title[Extreme Solitary Water Waves with Favorable Vorticity]
{Extreme Solitary Water Waves with Favorable Vorticity}

	\author[]{Jifeng Chu$^1$\quad Qixing Ding$^2$\quad Zihao Wang$^3$ \quad Yong Zhang$^{*4}$}

\address{$^1$ School of Mathematics, Hangzhou Normal University, Hangzhou 311121, China}
\address{$^2$  School of Mathematics and Statistics, Shanghai Polytechnic University,\newline Shanghai 201209, China}
\address{$^3$  Department of Mathematics, Shanghai Normal University, Shanghai 200234, China}
\address{$^4$  School of Mathematical Sciences, Jiangsu University, Zhenjiang 212013, China}

\email{qixingding@163.com (Q.  Ding)}
\email{wongtzuhao@163.com (Z. Wang)}
\email{18842629891@163.com (Y. Zhang)}

\thanks{Corresponding author: Yong Zhang, E-mail address:
zhangyong@ujs.edu.cn. On behalf of all authors, the corresponding
author states that there is no conflict of interest.
The research is partially supported by National Natural
Science Foundation of China No. 12301133 and the Postdoctoral Science
Foundation of China (No. 2023M741441, No. 2024T170353) and Jiangsu
Education Department (No. 23KJB110007).}

\date{December 14, 2026}

\begin{abstract}
In this paper, we investigate the limiting behavior of the solitary waves with nonnegative vorticity constructed in \cite{ChuWangZhang2026}. Starting from the global bifurcation curve of regular nodal elevation solitary waves obtained in \cite{ChuWangZhang2026}, we establish uniform bounds for the amplitude and the Froude number by means of an explicit flow-force identity. We then show that the conformal map is non-degenerate if the crest speed stays bounded away from zero and the free surface is a global graph. Finally, we show that every sequence for which the branch parameter tends to
infinity has a subsequence converging to a nontrivial extreme solitary wave with the same dimensionless far-field shear flow. In particular, the free surface of the extreme solitary wave is a symmetric global graph, and its only stagnation point is the crest. Moreover, we exclude a horizontal tangent crest and prove that the crest has a corner of 120 degrees.
\end{abstract}


\maketitle
\tableofcontents

\section{Introduction}

We study two-dimensional steady solitary water waves along the global bifurcation curves constructed in \cite{ChuWangZhang2026} with nonnegative vorticity in finite depth above a horizontal flat bed. The main goal of this paper is to characterize the extreme crests of these large-amplitude waves. Following the convention of \cite{csv}, we refer to nonnegative vorticity as \emph{favorable vorticity} and to nonpositive vorticity as \emph{adverse vorticity}. The sign of the vorticity strongly affects the geometry of large-amplitude waves. Under adverse vorticity, steady flows can exhibit critical layers and overhanging profiles, so the free surface need not remain a graph. For the favorable vorticity functions considered here, we will show that every regular wave on the solitary branch remains strictly unidirectional with a global graph free surface, and that any sequence approaching the large-amplitude end of the branch admits a subsequence converging to an extreme wave with stagnation at the crest.

Let us talk briefly about the history of the problem.
For irrotational  water waves, Amick and Toland \cite{amickarma} constructed the first global family of large-amplitude solitary waves and obtained an extreme wave in the limit. Under the assumptions of symmetry, monotonicity, and isolated stagnation, Amick, Fraenkel, and Toland \cite{amickacta} resolved the Stokes conjecture by proving that the limiting crest forms an included angle of $120^\circ$. V\u{a}rv\u{a}ruc\u{a} and Weiss~\cite{vwacta} subsequently established a generalized Stokes conjecture without assuming symmetry, monotonicity, or a priori isolated stagnation points, using a geometric free-boundary approach based on a variational monotonicity  formula to classify degenerate stagnation points, they later extended this method to rotational waves in~\cite{VW}.

Ter-Krikorov~\cite{TerKrikorov} proved the existence of small-amplitude solitary waves with vorticity. Hur~\cite{hur08} later gave a proof of the existence of small-amplitude rotational solitary waves by the Nash--Moser implicit function theorem. Wheeler~\cite{wsima} constructed global families of large-amplitude unidirectional solitary water waves and later derived bounds for the Froude number in~\cite{wjfm}. These papers rely on the assumptions that the flow is unidirectional and that the free surface is a global graph. To allow for critical layers and overhanging profiles, Haziot and Wheeler~\cite{susannaarma} used a conformal formulation to construct global solution curves for constant vorticity, and Chu, Wang, and Zhang~\cite{ChuWangZhang2026} recently extended their work to general analytic vorticity distributions.
The global theorem in~\cite[Theorem 1.1]{ChuWangZhang2026} leaves three limiting alternatives for the solitary-wave branch as the branch parameter tends to infinity: the surface speed may approach zero at the crest (i.e., crest stagnation), the conformal map may degenerate, or the Froude number may become unbounded. It remains open which alternative occurs. Our main contribution in this paper is to rule out the other alternatives and prove that only crest stagnation occurs, namely that the crest speed itself tends to zero. To this end, we need to use the comparison argument to estimate bounds for amplitude and Froude number.

We would like to mention that the comparison argument for regular unidirectional waves was applied in ~\cite{KKLbounds15,KKLBL17,LBL24} for the Benjamin--Lighthill conjecture. For favorable constant vorticity, Lokharu, Wahl\'en, and Weber~\cite{lww23} obtained a wave height bound without assuming periodicity of the wave. Haziot and Strauss~\cite{swsima} proved amplitude bounds along the periodic branches of~\cite{constantinacta}, and Strauss and Wheeler~\cite{swarma} obtained a slope bound for a class of symmetric periodic and solitary waves.

Finally, we outline the proof of our main result (Theorem~\ref{thm:main}, stated at the end of Section~\ref{sec:formulation}). We first compare the horizontal velocity on the crest axis with that of a laminar flow having the same depth and mass flux. By completing the square in the flow-force identity and invoking the Bernoulli condition at the crest, we obtain uniform bounds on the wave amplitude and the Froude number.

We next establish strict unidirectionality along the regular branch without assuming a priori that the free surface is a graph. Starting from small-amplitude waves, we use continuation to show that the horizontal velocity remains strictly positive throughout the closed fluid domain. The key observation is that a zero of the horizontal velocity on the free surface would produce a vertical tangent, which the pressure estimate rules out. Consequently, the free surface is a global graph. Pressure and surface-velocity estimates further show that a positive lower bound on the crest speed prevents conformal degeneration. Together with the uniform Froude number bound and the global alternative in Theorem~\ref{thm:large}, this forces the crest speed to tend to zero along the entire branch.

It remains to determine the crest geometry. Since the free surface is a graph, the classification of V\u{a}rv\u{a}ruc\u{a} and Weiss~\cite[Theorem~4.6]{VW} leaves two possibilities: a $120^\circ$ Stokes corner or a horizontal tangent. Both possibilities also arise in the classification of Kozlov and Lokharu~\cite[Corollary~2.2]{KL23} for extreme solitary waves obtained as limits of periodic waves with nonnegative vorticity. For more related details, we refer to~\cite{vjde,vwacta,pujde}.
However, a particular difficulty in our paper is that the criteria for excluding the case of horizontal tangent in \cite[Assumption~6.10 and Theorem~10.1]{VW} and \cite[Assumption~1.4 and Theorem~II]{du} do not apply.
We overcome this difficulty by exploiting surface monotonicity and
symmetry. If the crest had a horizontal tangent, the steep portions
of the free surface would occupy a vanishing fraction of its length
near the crest. A harmonic measure estimate then yields a lower bound
on the fluid speed directly beneath the crest that contradicts its
square-root upper bound. This establishes the $120^\circ$ Stokes
corner even when the vorticity does not vanish at the free surface.


\section[Preliminaries and Main Result]{Preliminaries and Main Result}
\label{sec:formulation}
\subsection[Scaling and governing equations]{Scaling and governing equations}

{We follow the scaling in \cite{ChuWangZhang2026}. We work in a frame moving with the wave and take the fluid density to be one. Let $d>0$ be the depth at infinity and $m>0$ the relative mass flux. We use $d$ as the length scale and $m$ as the scale for the stream function. The dimensionless variables are
\[
 (\widetilde X,\widetilde Y)=\frac{1}{d}(X,Y),\qquad
 \widetilde\Psi=\frac{\Psi}{m},\qquad
 (\widetilde U,\widetilde V)=\frac{d}{m}(U,V),\qquad
 \widetilde P=\frac{d^2}{m^2}(P-P_{\mathrm{atm}}),
\]
where $P_{\mathrm{atm}}$ is the atmospheric pressure. Let $g>0$ be the acceleration due to gravity and $Q$ the square of the surface speed at infinity in this frame. We set
\[
 \alpha=\frac{gd^3}{m^2},\qquad
 \mu=\frac{Qd^2}{m^2},\qquad
 \widetilde\gamma(p)=\frac{d^2}{m}\gamma_{\mathrm{dim}}(mp),
\]
where $\gamma_{\mathrm{dim}}$ is the dimensional vorticity function. We now drop the tildes. The depth at infinity and the relative mass flux are both one.

In the dimensionless physical coordinates $(X,Y)$, the fluid occupies an unbounded domain $\Omega$ above the flat bed $Y=0$. We parametrize the free surface $\mathcal S$ by $(\xi(x,1),\eta(x,1))$, $x\in\R$. The velocity $(U,V)$ and the pressure $P$ satisfy the steady Euler equations}
\begin{subequations}
	\label{euler}
	\begin{align}
		U_X+V_Y&=0 &&\mathrm{in~}\Omega\label{euler1},\\
		UU_X+VU_Y&=-P_X&&\mathrm{in~}\Omega \label{euler2},\\
		UV_X+VV_Y&=-P_Y-{\alpha}&&\mathrm{in~}\Omega,\label{euler3}
	\end{align}
together with the kinematic boundary conditions
\begin{align}
	U\eta_x-V\xi_x&=0\quad&&\mathrm{on~}\mathcal{S}\label{euler4},\\
	V&=0 &&\mathrm{on~}Y=0\label{euler5},
\end{align}
and the dynamic boundary condition
\begin{equation}
	{P=0}\quad\mathrm{on~}\mathcal{S}.\label{euler6}
\end{equation}
{For a solitary wave, we impose the far-field conditions}
\begin{equation}
	{\eta(x,1)\to1,\quad\xi(x,1)\to\pm\infty}\quad\mathrm{as~}x\to\pm\infty,\label{euler7}
\end{equation}
and
\begin{equation}
	{U(X,Y)\to\psi_{\mathrm{triv},y}(Y),\quad V(X,Y)\to0}
	\quad\mathrm{as~}X\to\pm\infty\label{euler8}
\end{equation}
\end{subequations}
{uniformly in $Y$. Here $\psi_{\mathrm{triv}}$ is the prescribed laminar stream function. In \eqref{euler8} we extend $\psi_{\mathrm{triv},y}$ continuously beyond $Y=1$.}

{We define the relative stream function $\Psi$ by $(\Psi_Y,-\Psi_X)=(U,V)$ and set $\Psi=0$ on the bed. We assume that $V_X-U_Y=\gamma(\Psi)$ for a real analytic vorticity function $\gamma$. The stream function satisfies}
\begin{subequations}\label{streamori}
	\label{streamphy}
	\begin{align}
		\Delta\Psi&=-\gamma(\Psi) &&\mathrm{in~}\Omega\label{streamori1},\\
        \Psi&={1} &&\mathrm{on~}\mathcal{S}\label{streamori2},\\
        \Psi&=0 &&\mathrm{on~}Y=0\label{streamori3},\\
        |\nabla\Psi|^2+{2\alpha(Y-1)}&={\mu} &&\mathrm{on~}\mathcal{S}\label{streamori4}.
	\end{align}
\end{subequations}
The prescribed unit-depth laminar profile satisfies
\begin{subequations}
	\label{laminar}
	\begin{align}
		&\psi_{\mathrm{triv},yy}=-\gamma(\psi_{\mathrm{triv}}),\\
		&\psi_{\mathrm{triv}}(0)=0,\\
		&\psi_{\mathrm{triv}}(1)=1,\\
		&\min_{[0,1]}\psi_{\mathrm{triv},y}>0\label{laminar4}.
	\end{align}
\end{subequations}
{We set}
\begin{equation*}
	G(p)=-\int_0^p\gamma(t)dt,\quad \mu=\psi_{\mathrm{triv},y}^2(1),\quad \alpha_{\mathrm{cr}}=\left(\int_0^1\frac{dy}{\psi_{\mathrm{triv},y}^2(y)}\right)^{-1},\quad F^2=\mu/\alpha.
\end{equation*}
Here $F$ is the Froude number. Along the branch we fix the dimensionless $\gamma$ and $\psi_{\mathrm{triv}}$. Thus $\mu$ and $\alpha_{\mathrm{cr}}$ are fixed, while $\alpha$ varies. For fixed physical depth $d$ and gravity $g$, the dimensional mass flux is $m=\sqrt{gd^3/\alpha}$.

\subsection[Conformal formulation]{Conformal formulation}

Let $\mathcal{R}:=\mathbb{R}\times(0,1)$ with upper boundary $\Gamma:=\mathbb{R}\times\{1\}$ and lower boundary $B:=\mathbb{R}\times\{0\}$. As is shown in \cite{ChuWangZhang2026},  a conformal mapping $H(x+iy)=\xi(x,y)+i\eta(x,y)$ maps $\mathcal{R}$ to $\Omega$, and we write
\[(X,Y)=(\xi,\eta)\quad \psi=\Psi\circ(\xi,\eta),\quad \eta=y+\zeta,\quad\psi=\psi_{\mathrm{triv}}+\phi,\quad w=\zeta|_{\Gamma},\]
where $(\phi,w)\in\mathcal{X}$ with
\begin{equation*}
	\begin{aligned}
		\mathcal X_b&=\{(\phi,w)\in C_b^{3+\beta}(\overline{\mathcal R})
		\times C_b^{3+\beta}(\Gamma):\phi|_{\Gamma\cup B}=0\},\\
		\mathcal X&=\mathcal X_b\cap
		\big(C_0^2(\overline{\mathcal R})\times C_0^2(\Gamma)\big).\\
	\end{aligned}
\end{equation*}
{Provided that $H$ is injective and $H'\ne0$ on $\overline{\mathcal R}$,
the problem \eqref{streamphy} with the far-field conditions \eqref{euler7}--\eqref{euler8} is equivalent to}
\begin{subequations}\label{eq:strip}
\begin{align}
 &\Delta\eta=0,\quad \Delta\psi=-\gamma(\psi)|\nabla\eta|^2
       \qquad&&\text{in }\mathcal R,\label{eq:strip1}\\
 &\psi=1,\quad\eta=1+w,\quad
 \psi_y^2=(\mu-2\alpha w)|\nabla\eta|^2&&\text{on }\Gamma,\label{eq:strip2}\\
 &\psi=\eta=0&&\text{on }B,\\
 &(\psi,\eta)\longrightarrow(\psi_{\mathrm{triv}},y)&&\text{as }|x|\to\infty.\label{eq:strip4}
\end{align}
\end{subequations}
We consider even $C_b^{3+\beta}$ solutions with $\beta\in(0,1)$, with $0<\alpha<\alpha_{\mathrm{cr}}$ and
\begin{equation}
	\label{eq:sigma}
	\sigma(w,\alpha):=\inf_{\overline{\mathcal{R}}}(\mu-2\alpha(\eta-1))|\nabla\eta|^2>0.
\end{equation}
The velocity field in the conformal coordinate is given by $(u,v)=(U,V)\circ(\xi,\eta)$, with
\begin{equation}
	\label{conformalvelocity}
	(u,v)=\bigg(\frac{\psi_x\eta_x+\psi_y\eta_y}{\eta_x^2+\eta_y^2},\frac{
		\psi_y\eta_x-\psi_x\eta_y}{\eta_x^2+\eta_y^2}\bigg).
\end{equation}
The nodal elevation properties are
\begin{equation}
	\label{eq:nodal}
	w>0\ \mathrm{on~}\Gamma,\quad v<0\ \mathrm{on~}\mathcal{R}^+\cup\Gamma^+,\quad\eta_x<0\ \mathrm{on~}\Gamma^+,
\end{equation}
where the superscript $+$ denotes the intersection with $\{x>0\}$.

\begin{lemma}\label{lem:physicalpositive}
For every regular nodal elevation solitary water wave, the conformal mapping $H(x+iy)=\xi(x,y)+i\eta(x,y)$ is injective on $\overline{\mathcal{R}}$ and maps $\overline{\mathcal{R}}$ onto $\overline{\Omega}$.
\end{lemma}
\begin{proof}
We follow the argument of \cite[Theorem~7.7]{ChuWangZhang2026}.
We choose the normalization $\xi(0,0)=0$. Then $\eta$ is even in $x$, and $\xi$ is odd in $x$.
By the maximum principle and Hopf's boundary point lemma, we have $\eta>0$ in $\mathcal R$ and $\xi_x=\eta_y>0$ on $B$.
In particular, $\xi(x,0)>0$ for all $x>0$.
Next, we determine the sign of $\xi$ in $\mathcal R^+\cup\Gamma^+$.
The function $\eta_x$ is harmonic in $\mathcal R^+$, vanishes on $B$ and on $\{x=0\}$, is negative on $\Gamma^+$ by \eqref{eq:nodal}, and tends to zero uniformly as $x\to+\infty$.
By the strong maximum principle, we obtain $\xi_y=-\eta_x>0$ in $\mathcal R^+$.
Together with $\xi(x,0)>0$ for $x>0$, this implies that $\xi>0$ in $\mathcal R^+\cup\Gamma^+$.

We now prove that $H$ is injective on $\overline{\mathcal R}$.
First, $\eta=0$ on $B$ and $\eta>0$ on $\Gamma$, so the images of $B$ and $\Gamma$ are disjoint.
Moreover, $\xi_x>0$ on $B$, so $H$ is injective on $B$.
On $\Gamma$, the function $\eta$ is strictly monotone on each half, and $\xi$ takes opposite signs on the two halves; hence $H$ is also injective on $\Gamma$.
Next, for sufficiently large $R>0$, consider the rectangle $Q_R=(-R,R)\times(0,1)$.
We have $\eta_y(\pm R,y)>0$ for $0\le y\le 1$, so $H$ maps the two open vertical sides of $Q_R$ to two simple arcs.
By the sign and oddness of $\xi$, these arcs lie in opposite half-planes, and by the monotonicity of $\eta(\pm R,\cdot)$, their heights lie strictly between $0$ and $\eta(R,1)$.
In contrast, the bottom edge of $Q_R$ maps to height $0$, and by evenness and \eqref{eq:nodal}, the top edge maps to heights at least $\eta(R,1)$.
Therefore, the images of the four sides meet only at the corners, which implies that $H(\partial Q_R)$ is a Jordan curve.
By the argument principle, $H$ maps $Q_R$ injectively onto the interior of this Jordan curve, and hence $H$ is injective on $\overline{Q_R}$.
This holds for every sufficiently large $R$, so $H$ is injective on $\overline{\mathcal R}$.
Finally, condition \eqref{eq:sigma} gives $|H'|=|\nabla\eta|>0$, which ensures that $H$ is conformal on $\mathcal R$.
Since $\xi_x=\eta_y\to1$ uniformly as $|x|\to\infty$, we have $|\xi(x,y)|\to\infty$ uniformly in $y$. Thus $H(\overline{\mathcal R})=\overline{H(\mathcal R)}=\overline\Omega$.
\end{proof}

\subsection[Flow force and the crest identity]{Flow force and the crest identity}

In physical coordinates, Bernoulli's law takes the form
\begin{equation}
	\label{bernoulli}
	P+\frac{1}{2}(U^2+V^2)+\alpha(Y-1)-G(\Psi)=\frac{\mu}{2}-G(1).
\end{equation}
For general vorticity, the flow force is given by
\begin{equation*}
    S=\int_{\mathcal C_x}\big[(P+U^2)\,dY-UV\,dX\big],
    \end{equation*}
where $\mathcal C_x$ is the image of $\{x\}\times[0,1]$, oriented from the bed to the free surface. In conformal coordinates, this gives
\begin{equation}
	\label{eq:flowforce}
	S(x;\psi,\eta,\alpha)=\int_0^1\left[\left(\frac{u^2-v^2}{2}-\alpha(\eta-1)+G(\psi)-G(1)+\frac{\mu}{2}\right)\eta_y+uv\eta_x\right]dy,
\end{equation}
{which is independent of $x$ by \cite[Lemma~6.1]{ChuWangZhang2026}.} The first integral of the laminar equation \eqref{laminar} is
\begin{equation*}
	\frac{1}{2}\psi_{\mathrm{triv},y}^2(y)={G(\psi_{\mathrm{triv}})-G(1)+\frac{\mu}{2}}.
\end{equation*}
For the laminar flow, the flow force is given by
\begin{equation*}
	S=\int_0^1\big[\psi_{\mathrm{triv},y}^2(y)-\alpha(y-1)\big]dy=\|\psi_{\mathrm{triv},y}\|_{L^2}^2+\frac{\alpha}{2}.
\end{equation*}
We denote \[h=1+\|w\|_{\infty}\]
to be the crest height, so that $h-1$ is the wave amplitude. Here $\|\cdot\|_{\infty}$ is the standard $L^\infty$-norm. It is easy to see that $\Psi(0,0)=0$ and $\Psi(0,h)=1$. We have the following crest identity,
\begin{lemma}
	\label{lem:crestid}
	We have
	\begin{equation}
		\label{eq:crest}
		q_c^2:=\Psi_Y^2(0,h)=\mu-2\alpha(h-1)>0.
	\end{equation}
	Moreover, we have the following identity
	\begin{equation}
		\label{eq:crestid}
		\int_0^h\left(\frac{1}{2}\Psi_Y^2(0,Y)+G(\Psi(0,Y))-G(1)+\frac{\mu}{2}\right)dY=\|\psi_{\mathrm{triv},y}\|_{L^2}^2+\frac{\alpha}{2}(h-1)^2.
	\end{equation}
\end{lemma}
\begin{proof}
	The evenness gives $\eta_x=\psi_x=0$ at $x=0$. The Cauchy-Riemann equation $\xi_y=-\eta_x$ gives $\xi(0,y)=0$. Since the harmonic function $\eta$ is positive above $y=0$, the Hopf's boundary point lemma implies that $\eta_y(0,0)>0$. Condition \eqref{eq:sigma} will prevent $|\nabla\eta|$ from vanishing. Since $\eta_x=0$ on $\{x=0\}$, we can deduce that $\eta_y(0,y)>0$. By the chain principle, we have
	\begin{equation*}
		\psi_y(0,y)=\Psi_Y(0,\eta(0,y))\eta_y(0,y).
	\end{equation*}
	Taking $y=1$ and applying \eqref{eq:strip}, we can deduce that \eqref{eq:crest} holds.
	
	On the axis $\{x=0\}$, the chain principle implies
	\begin{equation*}
		\psi_x=-v\eta_y=0,\qquad \psi_y=u\eta_y,
	\end{equation*}
	that is,
	\begin{equation*}
		v(0,y)=0,\qquad u(0,y)=\frac{\psi_y(0,y)}{\eta_y(0,y)}=\Psi_Y(0,\eta(0,y)).
	\end{equation*}
	Plug into \eqref{eq:flowforce} and notice that $dY=\eta_y(0,y)dy$, we have
	\begin{equation*}
		S=\int_0^h\left(\frac{1}{2}\Psi_Y^2(0,Y)+G(\Psi(0,Y))-G(1)+\frac{\mu}{2}\right)dY-\alpha\left(\frac{h^2}{2}-h\right).
	\end{equation*}
	Combining the conservation of  flow force with $\|\psi_{\mathrm{triv},y}\|_{L^2}^2+\alpha/2$, we can prove \eqref{eq:crestid}.
\end{proof}

{For the far-field analysis in Proposition~\ref{prop:extreme-tail-extraction},
we record the laminar boundary value problem and its flow force from
\cite[(6.5) and (6.9)]{ChuWangZhang2026}. Here $d>0$ denotes the
dimensionless depth of a possible laminar limit. After rescaling the
vertical coordinate to the unit interval, its profile satisfies}
\begin{equation}\label{hatpsi}
	\begin{cases}
		\hat{\psi}_{\mathrm{triv},yy}=-\gamma(\hat\psi_{\mathrm{triv}})d^2\quad &\mathrm{in~}(0,1),\\
		\hat\psi_{\mathrm{triv}}=1 \quad&\mathrm{on~}y=1,\\
		 \hat\psi_{\mathrm{triv}}=0 \quad&\mathrm{on~}y=0,\\
		\hat\psi_{\mathrm{triv},y}^2(1)={(\mu-2\alpha(d-1))d^2} \quad&\mathrm{on~}y=1.
	\end{cases}
\end{equation}
{Writing $\hat\psi=\hat\psi_{\mathrm{triv}}$ and substituting
$\eta=dy$, $u=\hat\psi_y/d$ and $v=0$ into \eqref{eq:flowforce}, we obtain}
\[
 \hat S(d)=\int_0^1\left[\frac{\hat\psi_y^2}{2d}
 +d\left(G(\hat\psi)-G(1)+\frac{\mu}{2}-\alpha(dy-1)\right)\right]dy.
\]
{Here $\hat S(d)$ is evaluated at the profile under consideration and
$\hat S(1)$ at the prescribed unit-depth profile $\psi_{\mathrm{triv}}$.}

\subsection[The main result]{The main result}

We recall the global bifurcation result for favorable vorticity from
\cite[Theorems~7.2, 7.6 and~7.7]{ChuWangZhang2026}. We choose the
parametrization so that the curve starts along the local branch of
\cite[Theorem~4.3]{ChuWangZhang2026}.

\begin{theorem}\label{thm:large}\cite[Theorem~7.7]{ChuWangZhang2026}
Fix $g>0$ and the physical far-field depth $d>0$.
Suppose that $\gamma$ is real analytic on $\R$, with $\gamma\geq0$ and
$\gamma'\leq0$, and that the prescribed dimensionless laminar profile
$\psi_{\mathrm{triv}}$ satisfies \eqref{laminar}.
Then there exists a global continuous curve
\[
 \mathscr C=\{(\phi(s),w(s),\alpha(s)):0<s<\infty\}
 \subset\mathcal X\times(0,\alpha_{\mathrm{cr}})
\]
of solutions to \eqref{eq:strip} satisfying \eqref{eq:sigma}, with
$(\phi(s),w(s),\alpha(s))\to(0,0,\alpha_{\mathrm{cr}})$ in
$\mathcal X\times\R$ as $s\downarrow0$.
Every solution on $\mathscr C$ is a symmetric wave of elevation satisfying
\eqref{eq:nodal}. Moreover, as $s\to\infty$,
\begin{equation}\label{eq:blowup}
 \min\left\{\inf_{\Gamma}(\mu-2\alpha(s)w(s)),\,
 \inf_{\Gamma}|\nabla\eta(s)|^2,\,\frac{1}{F(s)}\right\}\longrightarrow0.
\end{equation}
\end{theorem}

The first term in \eqref{eq:blowup} is the squared crest speed by
\eqref{eq:crest} and \eqref{eq:nodal}. In the following, we prove that this term tends
to zero along the entire branch as $s\to\infty$ and characterize
the extreme waves obtained along subsequences.

\begin{figure}
	\centering
	\includegraphics[width=0.7\linewidth]{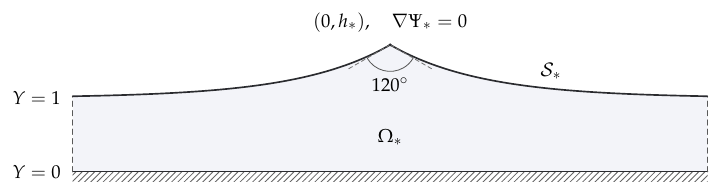}
	\caption{An extreme solitary wave}
	\label{fig:extreme-solitary-wave-fig}
\end{figure}

\begin{theorem}[Main result for extreme solitary water waves]\label{thm:main}
	{Let $\mathscr C$ be the global curve in Theorem~\ref{thm:large}.}
{For every sequence $s_n\to\infty$, the corresponding waves admit a
subsequence that converges in dimensionless physical coordinates,
in the sense of Theorem~\ref{thm:extreme-positive}, to a nontrivial
extreme solitary wave $(\Psi_*,z_*,\alpha_*)$ with the prescribed
far-field velocity profile $\psi_{\mathrm{triv},y}$.
The free surface is the graph of an even function $z_*$ that is
strictly decreasing for $X>0$. The crest $(0,h_*)$ is the unique
stagnation point, and
\[
 h_*-z_*(X)=\frac{|X|}{\sqrt3}+o(|X|)
 \qquad\text{as }X\to0.
\]
In particular, the crest has an included angle of $120^\circ$
(see Figure~\ref{fig:extreme-solitary-wave-fig}).}
\end{theorem}

\section{The Uniform Amplitude Bound}\label{amplitude}
In this section, we compare the flow on the crest axis $\{X=0\}$ with a laminar flow of the same depth and mass flux. Specifically, we complete the square in the crest flow-force identity and obtain a lower bound for the gravity parameter. On the other hand, the Bernoulli condition at the crest provides a complementary upper bound. Together, these two estimates yield uniform bounds on the wave amplitude and the Froude number. We then refine these bounds via the laminar depth function and evaluate them explicitly for constant vorticity. Throughout this section, we consider regular nodal elevation solutions with the prescribed laminar limit, and we assume that $\gamma\ge0$ and $\gamma'\le0$.

\subsection[Crest monotonicity and laminar comparison]{Crest monotonicity and laminar comparison}

We first prove that $\Psi(0,Y)$ is increasing and strictly concave in $Y$. This yields bounds on $\psi$ throughout $\mathcal R$.

\begin{lemma}\label{lem:crestmono}
	 Every stream function $\Psi$ satisfies
	\begin{equation}\label{eq:monocrest}
		\Psi_Y(0,Y)>0~\mathrm{and}~ \Psi_{YY}(0,Y)<-\gamma(\Psi(0,Y))\leq0,\quad\mathrm{for~}0<Y<h.
	\end{equation}
	In addition, we have $0<\psi<1$ throughout $\mathcal{R}$.
\end{lemma}
\begin{proof}
{By the proof of Lemma~\ref{lem:crestid}, $\eta_y>0$ on the axis
$\{x=0\}$. By \cite[(5.6a)]{ChuWangZhang2026}, the vertical velocity satisfies}
	\begin{equation*}
		\Delta v+\gamma'(\psi)|\nabla\eta|^2v=0.
	\end{equation*}
By \eqref{eq:nodal} and symmetry, $v<0$ in $\mathcal R^+$ and $v=0$ on $\{x=0\}$. Hopf's boundary point lemma gives $v_x(0,y)<0$ for $y\in(0,1)$. By \eqref{streamori1},
	\begin{equation*}
		\Psi_{YY}=-\gamma(\Psi)-\Psi_{XX}=-\gamma(\Psi)+V_X.
	\end{equation*}
On the crest axis, the chain rule gives
	\begin{equation}\label{eq:axis-ode}
	\Psi_{YY}(0,Y)=-\gamma(\Psi(0,Y))+\frac{v_x(0,y)}{\eta_y(0,y)}<-\gamma(\Psi(0,Y))\leq 0.
	\end{equation}
By \eqref{eq:strip2} and \eqref{eq:sigma}, $\psi_y$ never vanishes on $\Gamma$. Since $\psi_y(x,1)\to\sqrt{\mu}>0$ as $|x|\to\infty$, it is positive on $\Gamma$. In particular, $\Psi_Y(0,h)=\psi_y(0,1)/\eta_y(0,1)>0$.
	
By \eqref{eq:axis-ode}, $\Psi_Y(0,Y)$ is strictly decreasing in $Y$. Hence
$\Psi_Y(0,Y)>\Psi_Y(0,h)>0$ for $0\le Y<h$.
	Since $\Psi(0,0)=0$ and $\Psi(0,h)=1$, we have $0<\Psi(0,Y)<1$ for $0<Y<h$.
	
	Suppose that $\psi$ takes a value outside $(0,1)$ in $\mathcal R$. Then it attains a minimum or maximum in the interior of the strip. \eqref{conformalvelocity} will force $u=v=0$ at that point. The nodal sign of the vertical velocity $v$ will exclude points off the axis $\{x=0\}$, however, $\Psi_Y(0,Y)>0$ excludes points on this axis. Thus we can deduce $0<\psi<1$ throughout $\mathcal{R}$.
\end{proof}

The function $G$ satisfies
\begin{equation}\label{eq:primitive-sign}
	G(p)-G(1)=\int_p^1\gamma(t)d t\ge0
	\qquad\mathrm{for~}0\le p\le1.
\end{equation}
Increasing laminar flows also underlie the depth comparisons in \cite{KKLbounds15,LBL24}. Here we parametrize them by the squared
surface speed: for $\lambda>0$, define the laminar depth function
\begin{equation*}
	\mathsf d(\lambda)=\int_0^1\frac{d p}{\sqrt{\lambda+2G(p)-2G(1)}},\qquad
	d_0=\lim_{\lambda\downarrow0}\mathsf d(\lambda)\in(1,\infty].
\end{equation*}
The first integral of the laminar solution is
\begin{equation*}
	\psi_{\mathrm{triv},Y}^2(Y)=\mu+2G(\psi_{\mathrm{triv}}(Y))-2G(1),
	\qquad\mathsf d(\mu)=1.
\end{equation*}
The function $\mathsf d$ is strictly decreasing from $d_0$ to zero. Inverse function theorem gives
its inverse by $\lambda:(0,d_0)\to(0,\infty)$, so
\begin{equation*}
	\mathsf d(\lambda(d))=d,\qquad \lambda(1)=\mu.
\end{equation*}
For $1\le d<d_0$, let $\psi_{\mathrm{triv}}(Y;d)$ be the increasing profile on
$0\le Y\le d$ determined by
\begin{equation*}
	\begin{gathered}
		\psi_{\mathrm{triv},Y}(Y;d)=\sqrt{\lambda(d)+2G(\psi_{\mathrm{triv}}(Y;d))-2G(1)},\\
		\psi_{\mathrm{triv}}(0;d)=0,\qquad \psi_{\mathrm{triv}}(d;d)=1.
	\end{gathered}
\end{equation*}
The function $\psi_{\mathrm{triv}}(Y;d)$ is similar to the \emph{stream solution} in \cite{KK11}.
Of course, it satisfies $\psi_{\mathrm{triv},YY}(Y;d)=-\gamma(\psi_{\mathrm{triv}}(Y;d))$. Here $\lambda(d)$ is the square
of the surface velocity.
\begin{lemma}\label{lem:depth-interval}
	For every regular nodal elevation solitary wave,
	\begin{equation}\label{eq:crest-depth-comparison}
		\Psi_Y^2(0,Y)>q_c^2+2G(\Psi(0,Y))-2G(1)\quad\mathrm{for~}0\le Y<h,\qquad
		1<h<\mathsf d(q_c^2)<d_0.
	\end{equation}
	Moreover $\lambda$ is strictly decreasing and strictly convex.
\end{lemma}
\begin{proof}
	Multiplying \eqref{eq:monocrest} by $\Psi_Y(0,Y)>0$ and applying $G'=-\gamma$,
	the function $\Psi_Y^2(0,Y)-2G(\Psi(0,Y))$ is strictly decreasing in $Y$, which proves the first inequality in \eqref{eq:crest-depth-comparison}. Applying the Change of variables from $Y$ to $p=\Psi(0,Y)$ gives
	\[
	h=\int_0^1\frac{\dd p}{\Psi_Y(0,\Psi^{-1}(0,p))}
	<\int_0^1\frac{\dd p}{\sqrt{q_c^2+2G(p)-2G(1)}}.
	\]
	Since $q_c^2>0$, the upper bound is strictly below $d_0$.
	Finally,
	\[
	\begin{aligned}
		\mathsf d'(\lambda)&=-\frac{1}{2}\int_0^1(\lambda+2G(p)-2G(1))^{-3/2}\dd p<0,\\
		\mathsf d''(\lambda)&=\frac{3}{4}\int_0^1(\lambda+2G(p)-2G(1))^{-5/2}\dd p>0.
	\end{aligned}
	\]
	Consequently $\lambda'<0$ and
	$\lambda''=-\mathsf d''(\lambda)/(\mathsf d'(\lambda))^3>0$.
\end{proof}

\subsection[The flow-force identity and uniform bounds]{The flow-force identity and uniform bounds}

To obtain the amplitude bound, we need the following integral identity. For $1<h<d_0$, define
\begin{equation*}
	g(h)=\mu-\lambda(h),\quad \rho(h)=\frac{1}{(h-1)^2}\int_1^h g(t)dt,\quad J(h)=\frac{2}{h-1}\int_1^hg(t)dt-\mu.
\end{equation*}
By Lemma \ref{lem:depth-interval}, the function $g$ is strictly increasing and strictly concave, with $g(1)=0$ and $g(d_0^-)=\mu$.

\begin{lemma}\label{lem:general-square}
For every regular nodal wave of elevation under the assumptions of Theorem~\ref{thm:large}, we have
	\begin{equation}\label{eq:general-square}
		\int_1^hg(t)dt+R(h)=\alpha(h-1)^2,
	\end{equation}
	where
	\begin{equation*}
		R(h)=\int_0^h\left(\Psi_Y(0,Y)-\sqrt{\lambda(h)+2G(\Psi(0,Y))-2G(1)}\right)^2dY.
	\end{equation*}
	Thus we can deduce $\alpha>\rho(h)$.
\end{lemma}
 \begin{proof}
 	By Lemma~\ref{lem:depth-interval}, $\lambda(h)$ is defined at the
 	crest height. For convenience,  let
 	\[
 	B(r)=\int_0^1\sqrt{r+2G(p)-2G(1)}\dd p,
 	\qquad
 	L(h)=B(\lambda(h))+\frac{\mu-\lambda(h)}2h.
 	\]
 	Completion of a square and the endpoint values of $\Psi(0,\cdot)$ give
 	\begin{align*}
 		&\int_0^h\left\{\frac12\Psi_Y^2(0,Y)+G(\Psi(0,Y))-G(1)+\frac\mu2\right\}d Y\\
 		&\quad=\frac12R(h)+
 		\int_0^h \Psi_Y(0,Y)\sqrt{\lambda(h)+2G(\Psi(0,Y))-2G(1)}\dd Y
 		+\frac{\mu-\lambda(h)}2h\\
 		&\quad=\frac12R(h)+L(h).
 	\end{align*}
 	Since $B'(r)=\mathsf d(r)/2$ and $\mathsf d(\lambda(h))=h$,
 	\[
 	L'(h)=\frac12[\mu-\lambda(h)].
 	\]
 Likewise, the changing of variable $p=\psi_{\mathrm{triv}}(Y)$ gives
 	\[
 	L(1)=B(\mu)=\int_0^1\psi_{\mathrm{triv},Y}^2(Y)d Y=\|\psi_{\mathrm{triv},Y}\|_{L^2}^2.
 	\]
 	Notice that
 	\[L(h)=L(1)+\int_{1}^hL'(t)dt,\]
 and plug this into the crest flow force identity
 	\eqref{eq:crestid}, we can prove \eqref{eq:general-square}.
 	By \eqref{eq:crest-depth-comparison}, $\lambda(h)>q_c^2$,
 	and hence $R(h)>0$. Thus $\alpha>\rho(h)$.
 \end{proof}

 \begin{theorem}\label{thm:positive-main}
For every regular nodal wave of elevation under the assumptions of Theorem~\ref{thm:large}, we have
 \begin{equation*}
 	\|w\|_{\infty}<{\mu}/{\alpha_{\mathrm{cr}}}\leq 1,\quad \alpha>\alpha_{\mathrm{cr}}/{2}>0,\quad F^2\leq\frac{2\mu}{\alpha_{\mathrm{cr}}}\leq 2.
 \end{equation*}
 \end{theorem}
 \begin{proof}
 	Write
 	\[
 	I(r)=\int_0^1[r+2G(p)-2G(1)]^{-3/2}\dd p.
 	\]
 	The depth relation gives $\lambda'(d)=-2/I(\lambda(d))$ and
 	$I(\mu)=1/\alpha_{\mathrm{cr}}$. For $0<r\le\mu$, $G(p)\ge G(1)$ on $[0,1]$ implies
 	\[
 	r^{3/2}I(r)
 	=\int_0^1\left(\frac r{r+2G(p)-2G(1)}\right)^{3/2}\dd p
 	\le\mu^{3/2}I(\mu).
 	\]
 	Therefore, throughout $1<d<d_0$,
 	\[
 	\bigl(\lambda^{-1/2}\bigr)^{\prime}(d)
 	=\frac1{\lambda(d)^{3/2}I(\lambda(d))}
 	\ge\frac{\alpha_{\mathrm{cr}}}{\mu^{3/2}}.
 	\]
 	Integrating in $t\in [1,d]$, one yields
 	\begin{equation*}
 		\lambda(d)\le
 		\frac\mu{[1+(\alpha_{\mathrm{cr}}/\mu)(d-1)]^2}.
 	\end{equation*}
 	Consequently,
 	
\begin{equation}\label{eq:rho-explicit-lower}
 \begin{aligned}
  \rho(h)
  &=\frac1{\|w\|_{\infty}^2}\int_1^{1+\|w\|_\infty}[\mu-\lambda(t)]\dd t\\
  &\ge\frac{\mu}{\|w\|_{\infty}^2}
  \int_1^{1+\|w\|_\infty}
  \left(1-\frac{1}{[1+(\alpha_{\mathrm{cr}}/\mu)(t-1)]^2}\right)\dd t\\
  &=\frac{\alpha_{\mathrm{cr}}}
  {1+(\alpha_{\mathrm{cr}}/\mu)\|w\|_\infty}.
 \end{aligned}
\end{equation}

 	By Lemma~\ref{lem:general-square} and the positive crest speed,
 	\[
 	\frac{\alpha_{\mathrm{cr}}}{1+(\alpha_{\mathrm{cr}}/\mu)\|w\|_{\infty}}\le\alpha<\frac\mu{2\|w\|_\infty}.
 	\]
 	It follows that $\|w\|_\infty<\mu/\alpha_{\mathrm{cr}}$, and \eqref{eq:rho-explicit-lower} gives $\alpha>\alpha_{\mathrm{cr}}/2$.
 	Finally, the nonnegative vorticity on $[0,1]$ makes the velocity of laminar flow to	be nonincreasing. Hence
 	\[
 	\frac{\mu}{\alpha_{\mathrm{cr}}}
 	=\int_0^1\left(\frac{\psi_{\mathrm{triv},Y}(1)}{\psi_{\mathrm{triv},Y}(Y)}\right)^2d Y
 	\le1.
 	\]
 	The Froude bounds follow from $F^2=\mu/\alpha$. 	
 \end{proof}

\subsection[Refined bounds and constant vorticity]{Refined bounds and constant vorticity}

 \begin{theorem}\label{thm:positive-refined}
There exists a unique $h^*\in(1,d_0)$ such that $J(h^*)=0$. Moreover, for every regular nodal wave of elevation under the assumptions of Theorem~\ref{thm:large}, we have
 \begin{equation*}
 \|w\|_{L^\infty}<h^*-1,\quad \alpha>\frac{\mu}{2(h^*-1)}>0,\quad F^2<2(h^*-1).
 \end{equation*}
 \end{theorem}
 \begin{proof}
 	Since $g$ is strictly increasing, by L'Hospital rule,   we have
 	\begin{equation*}
 		J'(h)=\frac{2\left[(h-1)g(h)-\int_1^hg(t)dt\right]}{(h-1)^2}>0,\quad J(1^+)=-\mu.
 	\end{equation*}
 	If $d_0<\infty$, strict concavity will place $g$ strictly above the segment joining $(1,0)$ and $(d_0,\mu)$. Therefore,
 	\begin{equation*}
 		\int_1^{d_0}g(t)dt>\frac{\mu}{2}(d_0-1),\quad J(d_0^-)>0.
 	\end{equation*}
 	If $d_0=\infty$, the limit $g(h)\to\mu$ implies
 	\begin{equation*}
 		\frac{1}{h-1}\int_1^h g(t)dt\to \mu,\quad J(h)\to \mu>0.
 	\end{equation*}
 	Thus we can deduce that $J$ has a unique zero $h^*$.
 	
 	Lemma \ref{lem:general-square} and $q_c^2=\mu-2\alpha(h-1)>0$ give
 	\begin{equation*}
 		J(h)=2(h-1)\rho(h)-\mu\leq 2\alpha(h-1)-\mu<0.
 	\end{equation*}
 	The strict monotonicity of $J$ gives $h<h^*$. On the other hand, strict concavity of $g$ and $g(1)=0$ will imply
 	\begin{equation*}
 		\rho'(h)=\frac{(h-1)g(h)-2\int_1^h g(t)dt}{(h-1)^3}<0.
 	\end{equation*}
 	Hence
 	\begin{equation*}
 		\alpha\geq \rho(h)>\rho(h^*)=\frac{\mu}{2(h^*-1)}.
 	\end{equation*}
 	The definition $F^2=\mu/\alpha$ completes the proof.
 \end{proof}

 Now we give a concrete example for the amplitude bound for solitary water waves with constant vorticity. We should point out that the amplitude bound $h^*$ is far from the sharpest  one.

 \begin{corollary}\label{cor:positive-constant}
	For constant vorticity $\gamma\equiv\gamma_0$ with $0\le\gamma_0<2$, every regular nodal elevation wave satisfies the uniform amplitude, gravity parameter, and Froude number bounds
	\begin{equation*}
		\begin{gathered}
			\|w\|_\infty<\frac{2-\gamma_0}{2+\gamma_0},\qquad
			\alpha>\frac{(2-\gamma_0)(2\gamma_0^2+9\gamma_0+6)}{12(\gamma_0+2)}
			\ge\frac{\alpha_{\mathrm{cr}}}{2},\\
			F^2<2\frac{2-\gamma_0}{2+\gamma_0}.
		\end{gathered}
	\end{equation*}
\end{corollary}
\begin{proof}
	First assume that $\gamma_0\in(0,2)$. By \cite[Example~3.4]{ChuWangZhang2026}, we have $\mu=(1-\gamma_0/2)^2$ and $\alpha_{\mathrm{cr}}=1-\gamma_0^2/4$. On $[0,d]$, the laminar profile is $\psi_{\mathrm{triv}}(Y;d)=Y/d+\frac{1}{2}\gamma_0 Y(d-Y)$. Its surface velocity is $\psi_{\mathrm{triv},Y}(d;d)=d^{-1}-\frac{1}{2}\gamma_0 d$, which is positive for $1\le d<d_0:=\sqrt{2/\gamma_0}$. Thus $\lambda(d)=(d^{-1}-\frac{1}{2}\gamma_0 d)^2$ on $[1,d_0)$. Direct integration of $g(t)=\mu-\lambda(t)$ gives
\[
 \rho(d)=\frac1d-\frac{\gamma_0^2}{12}(d+2).
\]
Now set $H=4/(2+\gamma_0)$. We have $H>1$ and
\[
 d_0^2-H^2=\frac{2(2-\gamma_0)^2}{\gamma_0(\gamma_0+2)^2}>0,
\]
so $H\in(1,d_0)$. We substitute $H$ into $J(h)=2(h-1)\rho(h)-\mu$ and obtain
\[
 6J(H)=\frac{\gamma_0(2-\gamma_0)^2(\gamma_0+6)}{2(\gamma_0+2)^2}>0.
\]
The function $J$ is strictly increasing on $(1,d_0)$ and satisfies $J(h^*)=0$. Therefore, $h^*<H$.

The function $\rho$ is strictly decreasing on $(1,d_0)$, and we have $h<h^*<H$. Hence
\begin{equation*}
	\alpha>\rho(h)>\rho(H)
	=\frac{(2-\gamma_0)(2\gamma_0^2+9\gamma_0+6)}{12(\gamma_0+2)}.
\end{equation*}
Moreover, for $\gamma_0\in(0,2)$, direct computation gives
\[
	\rho(H)-\frac{\alpha_{\mathrm{cr}}}{2}
	=\frac{\gamma_0(2-\gamma_0)(\gamma_0+6)}{24(\gamma_0+2)}>0.
\]
The inequality $h<H$ yields $\|w\|_\infty<H-1=(2-\gamma_0)/(2+\gamma_0)$. Together with Theorem~\ref{thm:positive-refined}, the bound $h^*<H$ also gives $F^2<2(h^*-1)<2(H-1)=2(2-\gamma_0)/(2+\gamma_0)$. We have $\mu/\alpha_{\mathrm{cr}}=(2-\gamma_0)/(2+\gamma_0)$, so these amplitude and Froude number bounds agree with Theorem~\ref{thm:positive-main}.
	
	Finally, consider the irrotational case $\gamma_0=0$. Here the laminar flow is $\psi_{\mathrm{triv}}(y)=y$, which gives $\mu=\alpha_{\mathrm{cr}}=1$ and $G\equiv0$. Hence $\mathsf d(\lambda)=\lambda^{-1/2}$, so $d_0=\infty$ and $\lambda(d)=d^{-2}$ for all $d>0$. Direct integration of $g(t)=1-t^{-2}$ yields $\rho(d)=d^{-1}$ and
\[
 J(h)=2(h-1)\rho(h)-1=\frac{h-2}{h}.
\]
Thus the unique zero of $J$ is $h^*=2$. Theorem~\ref{thm:positive-refined} then gives the classical bounds $\|w\|_\infty<1$, $\alpha>1/2$, and $F^2<2$, which match the inequalities in the corollary at $\gamma_0=0$. For refined Froude number bounds in the irrotational setting, see \cite{lw26}.
\end{proof}
    \section[Unidirectionality of Regular Solitary Waves]{Unidirectionality of Regular Solitary Waves}\label{sec:unidirectionality}
We show that the horizontal velocity is positive for every regular wave on the branch. This implies that the free surface is a graph.

 Recall the fact that $P=0$ on the free surface $\mathcal{S}$ and Lemma \ref{lem:crestmono} implies $0<\Psi<1$ in the physical domain $\Omega$. Bernoulli's law gives the pressure function $P$ in the physical domain $\Omega$ with
 \begin{equation*}
 	P=\frac{\mu}{2}+\alpha(1-Y)-\frac{|\nabla\Psi|^2}{2}+G(\Psi)-G(1).
 \end{equation*}

 \begin{proposition}\label{prop:positive-graph}
 	Suppose that the hypotheses of Theorem~\ref{thm:large} hold. If $U\geq 0$ throughout the physical domain $\overline{\Omega}$, then $U>0$ throughout $\overline{\Omega}$. In particular, we have $\inf_{\overline\Omega}U>0$.
 \end{proposition}
 \begin{proof}
 	Differentiating \eqref{streamori1}  with respect to $Y$, we obtain
 	\begin{equation*}
 		\Delta U+\gamma'(\Psi)U=0,\quad\mathrm{in~}\Omega.
 	\end{equation*}
 	The strong maximum principle and \eqref{laminar4} imply $U>0$ in the fluid domain $\Omega$. On the bed $Y=0$, we have $V=V_X=0$, so
 	\begin{equation*}
 		U_Y=V_X-\gamma(\Psi)=-\gamma(0)\leq 0\quad\mathrm{on~}Y=0.
 	\end{equation*}
 	By Hopf's boundary point lemma, a zero of $U$ on the bed will give $U_Y>0$, which is a contradiction. On the free surface, \eqref{eq:strip2} and \eqref{eq:sigma} give $|\nabla\Psi|^2=\mu-2\alpha w>0$. Thus $|\nabla\Psi|^2>0$ on $\overline\Omega$. Following \cite{spiel,wahlenduke}, we compute
 	\begin{equation}
 	\label{eq:pressurepde}
 	\Delta P+
 	\frac{2P_X+2\gamma(\Psi)\Psi_X}{|\nabla\Psi|^2}P_X+
 	\frac{2P_Y+4\alpha+2\gamma(\Psi)\Psi_Y}{|\nabla\Psi|^2}P_Y
 	=-\frac{2\alpha[\alpha+\gamma(\Psi)U]}{|\nabla\Psi|^2}<0.
 	\end{equation}
 	We have $P\circ H\to\alpha(1-y)\geq0$ uniformly for $0\le y\le1$ as $|x|\to\infty$. Also, $P=0$ on $\mathcal{S}$ and $P_Y=-\alpha<0$ on the bed $\{Y=0\}$. Thus a negative minimum could occur only in the interior of $\Omega$, which contradicts \eqref{eq:pressurepde}. Now  we can deduce that $P>0$ in $\Omega$, and Hopf's boundary point lemma yields
 	\begin{equation}\label{eq:pressure-hopf}
 		\partial_{\mathbf{n}}P<0\quad\mathrm{on~}\mathcal{S},
 	\end{equation}
 	where $\mathbf{n}$ is the outward unit normal.
 	
 	If $U=0$ at a point of the free surface $\mathcal{S}$, then we must have  $V\ne0$ there. The kinematic condition \eqref{euler4} makes the tangent vertical at that point. Since $U$ has a minimum along the surface there, then we can deduce that $U_Y=0$ at such surface point. The horizontal Euler equation \eqref{euler2} gives $P_X=0$, which is equivalent to  $\partial_{\mathbf{n}}P=0$ at this point and contradicts \eqref{eq:pressure-hopf}.  At  far-fields, $U\circ H$ converges uniformly to $\psi_{\mathrm{triv},y}>0$. Combining this uniform lower bound in the far field with the positivity of \(U\) on compact subsets of $\overline\Omega$, we conclude that $\inf_{\overline\Omega}U>0$.
 \end{proof}

 \begin{corollary}
  Every solution on $\mathscr C$ in Theorem \ref{thm:large} satisfies $\inf u>0$. In particular, the free surface $\mathcal{S}$ is a global graph.
 \end{corollary}
 \begin{proof}
 By \eqref{conformalvelocity}, the map $(\phi,w)\mapsto u$ is continuous from the space $\mathcal X$ into $C_b^0(\overline{\mathcal R})$ on the open set where $\inf_{\overline{\mathcal R}}|\nabla\eta|>0$. By \eqref{eq:sigma}, this open set contains the regular branch $\mathscr C$. Therefore, the subset $\{\inf u>0\}$ is relatively open in $\mathscr C$.
We next show that this subset is also relatively closed. Suppose that a sequence of waves in this subset converges to another wave on $\mathscr C$. Then their horizontal velocities converge uniformly, and the limiting velocity satisfies $u\ge0$. Proposition~\ref{prop:positive-graph} then gives $\inf u>0$ for the limiting wave. Hence, the subset $\{\inf u>0\}$ is relatively closed in $\mathscr C$.
Finally, we show that this subset is nonempty. At the small-amplitude end, $(\phi(s),w(s))\to(0,0)$ in $\mathcal X$ as $s\downarrow0$, so $u(s)\to\psi_{\mathrm{triv},y}$ uniformly.\footnote{For earlier results on small-amplitude solitary waves and on their symmetry, see Groves and Wahl\'{e}n~\cite{GW} and Hur~\cite{Hur}, respectively.} By \eqref{laminar4}, the limit $\psi_{\mathrm{triv},y}$ has a positive minimum. Hence, $\inf u>0$ for small-amplitude waves on $\mathscr C$, and the subset is nonempty.
Since $\mathscr C$ is connected and the subset $\{\inf u>0\}$ is both relatively open and relatively closed in $\mathscr C$, it must equal  $\mathscr C$.
 	
 	On the free surface $\mathcal{S}$, $\psi_x=0$ and $\psi_y>0$. \eqref{conformalvelocity} gives
 	\begin{equation*}
 		u=\frac{\psi_y\eta_y}{|\nabla\eta|^2},\quad v=\frac{\psi_y\eta_x}{|\nabla\eta|^2}\quad\mathrm{on~}\mathcal{S}.
 	\end{equation*}
 	Thus $\xi_x=\eta_y>0$ on $\mathcal{S}$, we can deduce that $\mathcal{S}$ is a global graph with slope $dY/dX=v/u<0$ for $X>0$.
 \end{proof}

Now, we will give the estimates at wave crest and bed.

\begin{lemma}\label{lem:crest-conformal}
For every solution on $\mathscr C$, we have
\[
 \eta_y(0,1)>h>1,\qquad \eta_y(x,0)>1\quad\mathrm{for~}x\in\mathbb R.
\]
\end{lemma}
\begin{proof}
The maximum principle applied to the harmonic function $\eta$ gives
$y\le\eta(x,y)\le hy$. Since the wave is nontrivial, we have
$hy-\eta>0$ in $\mathcal R$, and this function vanishes at $(0,1)$.
Hopf's boundary point lemma gives $h-\eta_y(0,1)<0$. Likewise, $\eta-y>0$ in
$\mathcal R$ and vanishes on $y=0$. Applying Hopf's boundary point lemma once
again gives $\eta_y(x,0)>1$.
\end{proof}

\begin{lemma}\label{lem:uniform-bed}
	Let $h^*$ be the constant given by Theorem~\ref{thm:positive-refined}.
	For every solution on $\mathscr C$, we have
	\[
	U(X,0)>\psi_{\mathrm{triv},Y}(0;h^*)
	=\sqrt{\lambda(h^*)-2G(1)}>0.
	\]
\end{lemma}
\begin{proof}
	Since $h<h^*<d_0$, the flow $\psi_{\mathrm{triv}}(Y;h^*)$ is increasing on $[0,h^*]$ and $\psi_{\mathrm{triv}}(h^*,h^*)=1$. By the mean value theorem, the difference $Z=\Psi-\psi_{\mathrm{triv}}(Y;h^*)$ satisfies the following linear elliptic equation
	\begin{equation}\label{eq:Z-pde}
		\Delta Z+C(X,Y)Z=0\quad\mathrm{in~}\Omega,
	\end{equation}
	where $$C=\int_0^1 \gamma'\bigl(t\Psi+(1-t)\psi_{\mathrm{triv}}(Y;h^*)\bigr)\,dt\leq 0.$$
	It is clear that $Z$ vanishes on $Y=0$ and be positive on $\mathcal S$.  On $[0,1]$ the difference $D(y)=\psi_{\mathrm{triv}}(y)-\psi_{\mathrm{triv}}(y;h^*)$ satisfies the same one-dimensional comparison equation as \eqref{eq:Z-pde}, with a nonpositive coefficient, $D(0)=0$ and $D(1)=1-\psi_{\mathrm{triv}}(1;h^*)>0$. Thus $D\ge0$ by the maximum principle, and \eqref{eq:strip4} gives $Z(\xi(x,y),\eta(x,y))\to D(y)$ uniformly in $y$ as $|x|\to\infty$. The maximum principle and Hopf's boundary point lemma therefore imply
	\begin{equation*}
		\Psi_Y(X,0)>\psi_{\mathrm{triv},Y}(0;h^*),
	\end{equation*}

Since $\psi_{\mathrm{triv},YY}(Y;h^*)\le0$, we also have
\begin{equation*}
 \psi_{\mathrm{triv},Y}(0;h^*)
 \ge\frac1{h^*}\int_0^{h^*}\psi_{\mathrm{triv},Y}(Y;h^*)\,dY
 =\frac1{h^*}.
\end{equation*}

	which completes the proof.	
\end{proof}

\section{Surface Estimates and Conformal Degeneration}
\label{sec:conformal}

In the following, we write the physical free surface as $Y=z(X)$,
where $z(0)=h$. The preceding section gives $U>0$ in
$\overline\Omega$ and $z'(X)<0$ for $X>0$. By
Theorem~\ref{thm:positive-refined},
\[
 1\le z<h^*,\qquad
 \frac{\mu}{2(h^*-1)}<\alpha<\alpha_{\mathrm{cr}}
\]
The positivity of the pressure and Bernoulli's law also give
\begin{equation}\label{eq:uniform-physical-speed}
 |\nabla\Psi|^2
 \le\mu+2\alpha_{\mathrm{cr}}-2G(1)\le C^2\quad\mathrm{in~}\Omega.
\end{equation}
Throughout this section, the constants depend only on the prescribed
vorticity and the laminar flow at infinity, unless otherwise stated.

\subsection[A lower bound for the horizontal surface velocity]{A lower bound for the horizontal surface velocity}In this subsection, we use a modified pressure function and establish a uniform lower bound for the horizontal velocity along the free surface. Specifically, we prove that this velocity is bounded from below by the crest speed plus a fixed multiple of the drop in height from the crest. Consequently, we still control the surface velocity away from the crest even near stagnation.

 \begin{lemma}\label{lem:surface-speed}
	There exists a constant $k>0$, independent of the solution on
	$\mathscr C$, such that
	\begin{equation}\label{eq:kl-solitary-transfer}
		U(X,z(X))\ge q_c+k(h-z(X))\quad\mathrm{for~}X\in\mathbb R,
		\quad \mathrm{where~} q_c=U(0,h)>0.
	\end{equation}
\end{lemma}
\begin{proof}
	We apply the modified pressure argument in \cite[Proposition 3.3]{KL23}. The bounds for $\alpha$ allow us to choose $k>0$ sufficiently small such that
	\begin{equation}\label{eq:choosek}
		kC\leq \frac{\mu}{4(h^*-1)},\quad k(4\alpha_{\mathrm{cr}}C+\|\gamma\|_{L^\infty(0,1)} C^2)\leq\frac{\mu^2}{4(h^*-1)^2}.
	\end{equation}
	We claim that the function $P+k\Psi$ can not attain its local minimum at a point of interior of $\Omega$. If not, there exists some $(X_0,Y_0)\in\mathrm{Int~}\Omega$ such that
	\begin{equation}\label{eq:secondtest}
		P_X=-k\Psi_X,\quad P_Y=-k\Psi_Y,\quad\Delta(P+k\Psi)\geq0.
	\end{equation}
	Plugging \eqref{eq:secondtest} into \eqref{eq:pressurepde}, we have
	\begin{equation*}
		|\nabla\Psi|^2\Delta P=-2\alpha^2-2\alpha\gamma U+4k\alpha U+2k(\gamma-k)|\nabla\Psi|^2,
	\end{equation*} 	
	and thus
	\begin{equation*}
		\begin{aligned}
			|\nabla\Psi|^2\Delta(P+k\Psi)&=|\nabla\Psi|^2\Delta P+k|\nabla\Psi|^2\Delta\Psi\\
				&=-2\alpha^2-(\gamma-2k)(2\alpha U-k|\nabla\Psi|^2).
		\end{aligned}
	\end{equation*}
	Together with the fact that $U>0$, $\gamma\geq0$, $\alpha>0$, we have
	\begin{align*}
		-(\gamma(\Psi) - 2k)\left(2\alpha U - k|\nabla \Psi|^2\right)
		&= \underbrace{-2\alpha\gamma(\Psi)U}_{\le 0} + k\gamma(\Psi)|\nabla \Psi|^2 + 4k\alpha U \underbrace{- 2k^2|\nabla \Psi|^2}_{\le 0} \\
		&\le k\gamma(\Psi)|\nabla \Psi|^2 + 4k\alpha U \\
		&\le k\left(4\alpha_{\mathrm{cr}}C + \|\gamma\|_{L^\infty(0,1)}C^2\right).
	\end{align*}
	By \eqref{eq:choosek}, we have
	\[
	|\nabla \Psi|^2 \Delta(P + k\Psi)
	\le -2\alpha^2 + k\left(4\alpha_{\mathrm{cr}}C + \|\gamma\|_{L^\infty(0,1)}C^2\right)
	\le -2\alpha^2 + \alpha^2
	= -\alpha^2 < 0,
	\]
	which contradicts \eqref{eq:secondtest}. On $Y=0$,	$(P+k\Psi)_Y=-\alpha+kU<0$, while on the free surface $\mathcal S$, we have	$P+k\Psi=k$.  As $|x|\to\infty$, we have
	\[
	(P+k\Psi-k)\circ H\longrightarrow
	\alpha(1-y)-k(1-\psi_{\mathrm{triv}}(y))\geq0
	\]
	uniformly for $0\le y\le1$. The inequality follows from $1-\psi_{\mathrm{triv}}(y)\le C(1-y)$ and $kC<\alpha$. Thus any infimum below $k$ would be attained at finite $X$. The preceding argument excludes such a minimum. Thus $P+k\Psi\ge k$ throughout $\bar\Omega$.
	Since $P+k\Psi=k$ on $Y=z(X)$, the one-sided derivative from the fluid gives
	\begin{equation*}
		\partial_Y(P+k\Psi)|_{Y=z(X)}\leq0.
	\end{equation*}
	
Differentiating the surface pressure condition $P(X,z(X))=0$ gives $P_X+z_XP_Y=0$ on $Y=z(X)$.   \eqref{euler2} and the kinematic condition \eqref{euler4} with $V=Uz_X$ on the free surface $Y=z(X)$ then give
\[
 U\frac{d}{dX}U(X,z(X))=UU_X+VU_Y=-P_X=z_XP_Y.
\]
Thus the inequalities $P_Y+kU\le0$, $z_X<0$ and $U>0$ for $X>0$ imply that
\[
 \frac{d}{dX}\bigl(U(X,z(X))+kz(X)\bigr)
 =\frac{z_X}{U}(P_Y+kU)\ge0.
\]
Integrating from $0$ to $X$ gives $U(X,z(X))-q_c\ge k(h-z(X))$. The same estimate for $X<0$ can be obtained by evenness.\end{proof}

\subsection[Conformal nondegeneration and vanishing crest speed]{Conformal nondegeneration and vanishing crest speed}
We first obtain uniform positive lower bounds for $U$ and $|\nabla\eta|$
when $q_c$ is bounded away from zero. The proof uses
Lemmas~\ref{lem:uniform-bed} and~\ref{lem:surface-speed}. In view of
Theorem~\ref{thm:positive-main} and \eqref{eq:blowup}, these bounds
force $q_c(s)\to0$ as $s\to\infty$.

 \begin{proposition}\label{prop:kl-no-collapse}
	For every $\delta>0$, there exists a constant $c_\delta>0$ such
	that every solution on $\mathscr C$ with $q_c\ge\delta$ satisfies
	\[
	\inf_{\bar\Omega}U\ge c_\delta\quad\mathrm{and}\quad
	\inf_{\overline{\mathcal R}}|\nabla\eta|\ge c_\delta.
	\]
\end{proposition}
\begin{proof}
	Lemma~\ref{lem:uniform-bed} gives a uniform positive lower bound for $U$ on $Y=0$ and Lemma~\ref{lem:surface-speed} gives $U\ge\delta$ on $Y=z(X)$.
	Let
	\[
	m=\min\{\delta,\psi_{\mathrm{triv},Y}(0;h^*),\sqrt\mu\},
	\qquad \ell=\sqrt{\|\gamma'\|_{L^\infty(0,1)}}.
	\]
	The function $me^{-\ell Y}$ satisfies
	\[
	(\Delta+\gamma'(\Psi))(me^{-\ell Y})\ge0,
	\]
	and  $me^{-\ell Y}\leq U$ on $Y=0$ and $Y=z(X)$ and at infinity. Since
	$\Delta U+\gamma'(\Psi)U=0$, the maximum principle gives
	\[
	U(X,Y)\ge me^{-\ell Y}\ge me^{-\ell h^*}>0.
	\]
	
	Let $H^{-1}(z)=S(X,Y)+iT(X,Y)$ be the inverse of the conformal mapping $H$ from $\Omega$ to $\mathcal{R}$. Then $T$ is harmonic in $\Omega$, with vanishing boundary values  on $Y=0$ and be $1$ on the free surface $\mathcal S$. Choose $A>0$ sufficiently
	large such that $A|\nabla\Psi|^2\ge\gamma(\Psi)$ and let
	\begin{equation*}
		E(p)=\frac{e^{Ap}-1}{e^A-1}.
	\end{equation*}
	We have
	\[
	\Delta E(\Psi)
	=E'(\Psi)\bigl(A|\nabla\Psi|^2-\gamma(\Psi)\bigr)\ge0.
	\]
	The functions $E(\Psi)$ and $T$ have the same boundary values.
	At infinity, $E(\psi_{\mathrm{triv}}(Y))$ is convex on $[0,1]$
	and hence lies below $Y$. The maximum principle therefore gives
	$E(\Psi)\le T$. Taking outward normal derivatives on the free
	surface, where equality holds, yields
	\[
	0<\partial_{\mathbf n}T
	\le E'(1)\partial_{\mathbf n}\Psi
	=E'(1)|\nabla\Psi|\le E'(1)C.
	\]
	On the bed, Lemma~\ref{lem:crest-conformal} gives $0<T_Y(\xi(x,0),0)=1/\eta_y(x,0)<1$. Since
	$|\nabla T|$ is the modulus of the derivative of  inverse  conformal map and tends to $1$ at infinity, the maximum modulus principle then gives $\sup_{\bar\Omega}|\nabla T|\le C_\delta$.
	Consequently, we have
	\[
	|H'|=|\nabla\eta|
	=\frac1{|\nabla T|\circ H}\ge C_\delta^{-1},
	\]
	which completes the proof.
\end{proof}

\begin{corollary}\label{cor:forced-crest}
Along the global curve $\mathscr C$ in Theorem~\ref{thm:large},
we have
\[
 q_c(s)\longrightarrow0\quad\mathrm{as~}s\to\infty.
\]
\end{corollary}
\begin{proof}
Suppose that $q_c(s_n)\ge\delta>0$ for a sequence $s_n\to\infty$.
Since the crest is the highest point of the free surface,
\[
 \inf_\Gamma(\mu-2\alpha(s_n)w(s_n))=q_c^2(s_n)\ge\delta^2.
\]
Proposition~\ref{prop:kl-no-collapse} also bounds
$\inf_\Gamma|\nabla\eta(s_n)|^2$ away from zero. Finally,
Theorem~\ref{thm:positive-main} gives a uniform upper bound for
$F(s_n)$. These estimates contradict \eqref{eq:blowup}.
\end{proof}

\subsection[Uniform local regularity away from stagnation]{Uniform local regularity away from stagnation}

To extract an extreme wave, we shall also need uniform local
estimates away from the points where $U$ vanishes.

\begin{lemma}\label{lem:conformal-reg}
Let $(\psi,\eta)$ be a regular nodal elevation solitary water wave on $\mathscr C$. Suppose that there exist constants $L\ge0$ and $m>0$ such that
\[
 U\ge m\quad\mathrm{in~}\overline\Omega\cap\{X\ge L\},
\]
then for every $\delta>0$, there exist constants $c, C, \rho>0$, depending only on $m$, $\delta$, and the fixed data, such that  for every $(X,Y)\in \mathcal S$ with $X\ge L+\delta$, the half-disk $B_\rho$, defined as the intersection of $\overline{\mathcal R}$ with the disk of radius $\rho$ centered at $H^{-1}(X+iY)$, satisfies
\[
 0<c\le|H'|\le C,\qquad
 \|\psi\|_{C^{3+\beta}(B_\rho)}+\|\eta\|_{C^{3+\beta}(B_\rho)}\le C.
\]
Consequently, the  free surface $\mathcal S$ in the physical coordinate  and the stream function $\Psi$ in the physical coordinate have uniform local $C^{2+\beta}$ bounds there. The same estimates hold for $X\le -L-\delta$ by symmetry. If $U\ge m$ holds globally in $\overline\Omega$, then the estimates hold globally.
\end{lemma}\begin{proof}
We first localize the inverse-map comparison in
Proposition~\ref{prop:kl-no-collapse}. As before, let $T$ denote the imaginary part of $H^{-1}$ and set
\[
 A=\frac{\|\gamma\|_{L^\infty(0,1)}+4\pi^2/\delta^2}{m^2},
\]
and define the convex function
\[
 E(p)=\frac{e^{Ap}-1}{e^A-1}.
\] It is easy to verify that $E$ satisfies $E(0)=0$, $E(1)=1$, $E''=AE'$ and $0\le E\le E'$ on
$[0,1]$.  Define
\[
 \vartheta(X)=
 \begin{cases}
 \sin(2\pi(X-L)/\delta),&L<X<L+\delta/4,\\
 1,&X\ge L+\delta/4.
 \end{cases}
\]
It is easy to check that the function $\vartheta$ is $C^1$, with $\vartheta'\ge0$ and
$\vartheta''\ge-4\pi^2\vartheta/\delta^2$ in the distributional
sense. Since \eqref{eq:nodal} gives $\Psi_X=-V\ge0$ for $X>0$, we obtain
\begin{align*}
 \Delta(\vartheta E(\Psi))
 &=\vartheta E'(\Psi)
       \bigl(A|\nabla\Psi|^2-\gamma(\Psi)\bigr)
   +2\vartheta'E'(\Psi)\Psi_X+\vartheta''E(\Psi)\\
 &\ge\vartheta E'(\Psi)
       \bigl(Am^2-\|\gamma\|_{L^\infty(0,1)}-4\pi^2/\delta^2\bigr)
 =0.
\end{align*}
On $X=L$ and the bed $Y=0$, we have $\vartheta E(\Psi)=0\le T$, while on the
free surface $\mathcal S$, we have $\vartheta E(\Psi)=\vartheta\le T=1$. At far fields, we have
$E(\psi_{\mathrm{triv}})\le Y$ by the convexity property of $E(\psi_{\mathrm{triv}})$
as above. By the maximum principle we can deduce  $\vartheta E(\Psi)\le T$.

For $X\ge L+\delta/4$, equality $\vartheta E=T$ holds on the free surface $\mathcal S$, and
comparison of the normal derivatives gives
$\partial_{\mathbf n}T\le E'(1)|\nabla\Psi|\le E'(1)C$.
Moreover, since $\psi-y$ is superharmonic with vanishing boundary condition on
$\Gamma\cup B$ and   nonnegative limit at infinity, the maximum principle gives $\psi\ge y$, so $0<\psi_y\le1$ on
$\Gamma$. Since
\[
 \partial_{\mathbf n}T=|H'|^{-1},\qquad \psi_y=|\nabla\Psi|\,|H'|\quad\mathrm{on~}\Gamma,
\]
we have
\begin{equation}\label{eq:local-surface-J}
 \frac1{E'(1)C}\le|H'|\le\frac1m \quad\mathrm{on~}\Gamma\mathrm{~where~}X\ge L+\delta/4.
\end{equation}
On this part of the boundary, we have
\[
 \xi_x=\eta_y=\frac{U}{|\nabla\Psi|}|H'|
 \ge\frac{m}{E'(1)C^2}>0.
\]
Thus the physical and conformal horizontal coordinates are uniformly comparable there.

We next extend these estimates into the strip. Similar comparison of $\eta$ with $y$ and $h^*y$ gives $1\le\eta_y\le h^*$ on $y=0$, while the global graph property  gives $\eta_y>0$ on $\Gamma$. The
maximum principle applied for the harmonic function $\eta_y$ yields
\[
 \eta_y\ge1-y,\qquad |1/H'|\le\frac1{1-y}.
\]
Harmonic gradient estimates \cite[Theorem 2.10]{Ts}  for $0\le\eta\le h^*$, with odd
symmetric across $y=0$, also give
\[
 |H'|=|\nabla\eta|\le\frac{C}{1-y}\quad\mathrm{for~}0\le y<1.
\]
Choose an interval $[a,b]$ on the top boundary on which
\eqref{eq:local-surface-J} holds. On $[a,b]\times[0,1]$ consider the holomorphic functions
\[
\begin{gathered}
 F_1(z)=(x-a+i(y-1))(x-b+i(y-1))H'(x+iy),\\
 F_2(z)=\frac{(x-a+i(y-1))(x-b+i(y-1))}{H'(x+iy)}.
\end{gathered}
\]
On each vertical side, one of the factors cancels the possible growth of order $(1-y)^{-1}$. The maximum modulus principle, together with the bed and surface estimates, therefore gives
\[
 0<c_r\le|H'|\le C_r
 \quad\mathrm{on~}[a+r,b-r]\times[0,1]
\]
for every $0<r<(b-a)/2$.
The constants depend only on the interval width, $r$, $m$, $\delta$, and the fixed data. Uniform widths are available because $\xi_x\le1/m$ on the relevant part of $\Gamma$: the conformal
distance between the physical levels $L+\delta/4$ and
$L+\delta$ is at least $3m\delta/4$. We may therefore use
rectangles of half-width $m\delta/4$ centered at every required
surface point and obtain the estimates on their inner halves.

We now localize the proof of \cite[Theorem~A.1]{ChuWangZhang2026}.
On the smaller rectangle, we have $0\le\psi\le1$, $0\le\eta\le h^*$, and
$|\nabla\psi|\le C|H'|$. Since $\eta_y>0$ in the strip and $U\ge m$
on the corresponding surface arc, Bernoulli's law gives
\[
 \mu-2\alpha(\eta(x,y)-1)
 \ge \mu-2\alpha(\eta(x,1)-1)\ge m^2.
\]
Together with the two-sided bounds on $|H'|$, this verifies
\cite[(A.1)]{ChuWangZhang2026} on the rectangle.
Set $\rho=\min\{1/8,m\delta/32\}$. The half-disk $B_{2\rho}$ lies
in this rectangle. All estimates below are taken on successively
smaller concentric half-disks, ending with $B_\rho$.

By \eqref{eq:strip1}, $\Delta\psi=-\gamma(\psi)|H'|^2$ is uniformly
bounded. Since $\psi-1$ vanishes on the flat edge, local boundary
$W^{2,p}$ estimates with $p>2/(1-\beta)$ and Sobolev embedding give
a uniform $C^{1,\beta}$ bound for $\psi$. The function
$\mathcal A=\log|H'|$ is bounded and harmonic, with trace
\[
 \mathcal A=\log\psi_y-\tfrac12\log(\mu-2\alpha w)
 \qquad\text{on }\Gamma\cap B_{2\rho}.
\]
Both logarithms have arguments bounded away from zero, since
$\psi_y=|H'|\sqrt{\mu-2\alpha w}\ge cm$ there. As $w$ is uniformly
Lipschitz on this arc, the trace is uniformly $C^\beta$ on a smaller
interval. Local Dirichlet estimates give the same bound for $\mathcal A$
up to the flat edge. To see this, multiply the trace by a smooth cutoff
equal to $1$ on a smaller interval. Subtract the half-plane Poisson
extension of this product from $\mathcal A$ and reflect the harmonic
remainder oddly across that interval. Interior gradient estimates then give
\[
 |H''|=|H'|\,|\nabla\mathcal A|\le C(1-y)^{\beta-1}.
\]
For two nearby points at distance $r$, move each vertically downward,
if necessary, to a distance $r$ from $\Gamma$, and join the resulting
points by a segment. Integrating this estimate along the three segments
gives a uniform $C^\beta$ bound for $H'$ and hence a $C^{1,\beta}$
bound for $\eta$.

For $j=1,2$, suppose that $\psi$ and $\eta$ are bounded in
$C^{j,\beta}$. The right-hand side of the equation for $\psi$ is then
bounded in $C^{j-1,\beta}$, so the boundary Schauder estimates give
a $C^{j+1,\beta}$ bound for $\psi$. The trace formula above now gives
a $C^{j,\beta}$ bound for $\mathcal A$ on the flat edge and hence,
by local Dirichlet estimates, up to that edge. The identity
$H''=H'(\mathcal A_x-i\mathcal A_y)$ yields the $C^{j+1,\beta}$ bound
for $\eta$. Iterating for $j=1$ and $j=2$ gives the asserted $C^{3,\beta}$ bounds.

The lower bounds for $|H'|$ and for $\xi_x$ on the surface, together
with the derivative bounds just obtained, give uniform local inverse
estimates. They transfer the bounds to the physical free surface and
stream function. Interior and flat-bed Schauder estimates cover the
rest of the region $X\ge L+\delta$.

If $U\ge m$ holds throughout the fluid, then the cutoff $\vartheta$ is unnecessary. In this case, we use $E(\Psi)\le T$ directly and obtain global estimates. The assertion for the left side follows by symmetry.
\end{proof}

\section[Compactness and Existence of an Extreme Solitary Wave]{Compactness and Existence of an Extreme Solitary Wave}\label{sec:extreme}

\subsection[Local compactness]{Local compactness}

Let $s_n\to\infty$ and let
$(\phi_n,w_n,\alpha_n):=(\phi,w,\alpha)(s_n)$ be a sequence on the curve
$\mathscr C$ in Theorem \ref{thm:large}. By Corollary~\ref{cor:forced-crest}, we have
$q_n:=U_n(0,h_n)\to0$, where $h_n=z_n(0)$. In the previous sections, we have shown
\[
1\le z_n\le h^*<d_0,\qquad
\frac{\alpha_{\mathrm{cr}}}{2}\le\alpha_n\le\alpha_{\mathrm{cr}},
\qquad |\nabla\Psi_n|\le C,\qquad U_n(X,0)\ge\frac1{h^*}.
\]
In this section, all  the constants are independent of $n$. Recall $h^*$ is defined in Section \ref{amplitude} as the amplitude bound. By Lemma \ref{lem:surface-speed}, there exists $k>0$ sufficiently small such that
\begin{equation}\label{eq:compact-surface-U}
			U_n(X,z_n(X))\ge q_n+k(h_n-z_n(X)).
	\end{equation}

\begin{lemma}\label{lem:surface-compact}
	The free surfaces $z_n$ are uniformly bounded in $C^{0,2/3}(\R)$. Moreover,  $z_n$ converges locally uniformly to
	an even continuous function $z_*$ that is nonincreasing on $[0,\infty)$ 	after extracting a subsequence.
	Along this subsequence,
	\[
	\alpha_n\to\alpha_*,\qquad
	h_n\to h_*:=z_*(0)=1+\frac\mu{2\alpha_*},\qquad
	h_*-1\ge\frac\mu{2\alpha_{\mathrm{cr}}}>0.
	\]
\end{lemma}
\begin{proof}
	On the physical  free surface $Y=z_n(X)$, the kinematic boundary condition \eqref{euler4} is
	\begin{equation*}
		V_n(X,z_n(X))=z_{n,X}(X)U_n(X,z_n(X)),
	\end{equation*}
	thus we have
	\begin{equation*}
		|\nabla \Psi_n|^2=U_n^2+V_n^2=U_n^2(1+z_{n,X}^2(X))\quad\mathrm{on~}Y=z_n(X).
	\end{equation*}
For $X>0$, Bernoulli's law \eqref{bernoulli} and \eqref{eq:compact-surface-U} give
	\begin{equation*}
		|z_{n,X}(X)|^2=\frac{q_n^2+2\alpha_n(h_n-z_n)}{U_n^2(X,z_n(X))}-1\leq\frac{2\alpha_{\mathrm{cr}}}{k^2(h_n-z_n)}.
	\end{equation*}
	That is,
	\begin{equation*}
		\frac{2}{3}\frac{d}{dX}(h_n-z_n)^{3/2}\leq\frac{\sqrt{2\alpha_{\mathrm{cr}}}}{k}.
	\end{equation*}
	Thus we have
	\begin{equation}
		\label{eq:differineq}
		\frac{d}{dX} (h_n-z_n)^{3/2}\leq C.
	\end{equation}
	Integrating \eqref{eq:differineq} in $0\leq X_1<X_2$ and noticing the monotonicity we have
	\begin{equation}\label{eq:hzest1}
(h_n - z_n(X_2))^{3/2} - (h_n - z_n(X_1))^{3/2}
= \int_{X_1}^{X_2} \frac{d}{dX} (h_n - z_n(X))^{3/2} \, {d}X\leq C(X_2-
X_1).
	\end{equation}
	For any $0\leq a<b$, notice the following inequality
	\[(b-a)^{3/2}\leq b^{3/2}-a^{3/2},\]
	together with \eqref{eq:hzest1}, we have
	\begin{equation*}
		|z_n(X_2)-z_n(X_1)|\leq C^{2/3}|X_2-X_1|^{2/3}.
			\end{equation*}
			Evenness gives the same estimate on $\mathbb{R}.$ The asserted convergence now follows from the Arzel\`a--Ascoli theorem and a standard diagonal argument. Finally, taking a limit in $q_n^2+2\alpha_n(h_n-1)=\mu$ will complete the proof.
\end{proof}
To apply the argument in \cite{VW}, we give the (Lipschitz-)continuous extension for the stream function $\Psi$,  we define $\tilde\Psi$ on $\mathbb R^2$ as
\begin{equation*}
	\tilde\Psi=\begin{cases}
		1\quad &\mathrm{for~}Y\geq z(X),\\
			\Psi \quad&\mathrm{for~}0<Y<z(X),\\
		0\quad &\mathrm{for~}Y\leq 0.
	\end{cases}
\end{equation*}For convenience, in the following analysis, we may drop the tilde.

\begin{lemma}\label{lem:stream-compact}
The extended stream functions $\Psi_n$ are uniformly Lipschitz on $\R^2$ and admit a subsequence converging locally uniformly to a function $\Psi_*$. Its restriction to $\Omega_*:=\{(X,Y):0<Y<z_*(X)\}$ satisfies
\[
 \Delta\Psi_*=-\gamma(\Psi_*)\quad\mathrm{in~}\Omega_*,\qquad
 \Psi_*(X,0)=0,\qquad\Psi_*(X,z_*(X))=1.
\]
For every $\beta\in(0,1)$, the original stream functions converge in $C^{2,\beta}$ locally in $\Omega_*$ and locally up to the flat bed from the fluid side.
\end{lemma}
\begin{proof}
The continuous boundary traces of $\Psi_n$ coincide with the prescribed data,  that is, $\Psi_n=0$ on the bed $Y=0$ and $\Psi_n=1$ on the free surface $Y=z_n(X)$, while  the gradient of the extended function $\tilde\Psi_n$  in the distributional  sense equals $\nabla\Psi_n$ in the fluid domain $\Omega_n$ and vanishes almost everywhere on $\mathbb R^2\setminus\Omega_n$.

By \eqref{eq:uniform-physical-speed}, the extended \(\{\Psi_n\}\) is uniformly Lipschitz on \(\mathbb R^2\). The Arzel\`a--Ascoli theorem then gives a subsequence converging locally uniformly to a Lipschitz limit \(\Psi_*\) on \(\mathbb R^2\).

Fix $0<\beta<\beta_1<1$ and a compact set $K\subset\Omega_*\cup\{Y=0\}$. We can cover $K$ by finitely many interior balls and upper half-balls with centers on the bed  with  their radius
 sufficiently small. Then the concentric balls and half-balls of twice the radius lie strictly below the limiting surface $z_*$. The local uniform convergence of $z_n$ ensures that these larger sets also stay below $z_n$ for all large $n$. On these sets, the velocity bound and the smoothness of $\gamma$ give a uniform $C^{0,\beta_1}$ bound for $-\gamma(\Psi_n)$. Moreover, $\Psi_n=0$ on the flat bed. We apply the interior Schauder estimate on the balls and the boundary Schauder estimate on the half-balls; see \cite[Theorems~6.2 and~6.6]{Ts}. These estimates give a uniform $C^{2,\beta_1}$ bound for $\Psi_n$ on $K$. The compact embedding and the locally uniform convergence imply that $\Psi_n\to\Psi_*$ in $C^{2,\beta}$ on $K$ from the fluid side. We take the limit in the interior and obtain $\Delta\Psi_*=-\gamma(\Psi_*)$.

Finally, the boundary condition $\Psi_*(X,0)=0$ is preserved along $Y=0$. For the upper boundary, the uniform  equi-continuity of \(\{\Psi_n\}\) and the locally uniform convergence $z_n\to z_*$ combine with the estimate
\[
|\Psi_*(X,z_*(X))-1|\le |\Psi_*(X,z_*(X))-\Psi_n(X,z_*(X))|+C|z_*(X)-z_n(X)|,
\]
we can deduce  that $\Psi_*(X,z_*(X))=1$ for all $X\in\mathbb R$. The proof is complete.
\end{proof}
\subsection[Crest velocity and regularity away from the crest]{Crest velocity and regularity away from the crest}

\begin{lemma}\label{lem:bulk-crest}
The limiting velocity extends continuously to $(0,h_*)$ with value
zero. Speaking more precisely,
\begin{equation}\label{eq:extreme-crest-speed}
 |\nabla\Psi_*(X,Y)|^2\le C(h_*-Y)
 \le C|(X,Y)-(0,h_*)|\qquad\mathrm{in~}\Omega_*.
\end{equation}
\end{lemma}
\begin{proof}
The nonnegative pressure and Bernoulli's law \eqref{bernoulli} give
\[
 |\nabla\Psi_n|^2
 \le\mu+2\alpha_n(1-Y)+2G(\Psi_n)-2G(1).
\]
Taking limit at interior points and using
$\mu=2\alpha_*(h_*-1)$ and \eqref{eq:primitive-sign}, we obtain
\[
 |\nabla\Psi_*|^2
 \le2\alpha_*(h_*-Y)+2\|\gamma\|_{L^\infty(0,1)}(1-\Psi_*).
\]
The Lipschitz estimate in Lemma~\ref{lem:stream-compact} yields
$1-\Psi_*(X,Y)\le C(z_*(X)-Y)\le C(h_*-Y)$, which completes the proof.
\end{proof}

\begin{lemma}\label{lem:local-tail-reg}
Assume that \(z_*(X) < h_*\) for every \(X>0\). Then for every \(\eps>0\), there exists a constant \(c_\eps>0\) such that for all sufficiently large \(n\),
\[
 U_n(X,Y)\ge c_\eps \qquad \mathrm{for~}|X|\ge\eps,\quad 0\le Y\le z_n(X).
\]
Furthermore, there exists \(\beta\in(0,1)\) such that
\[
z_n \longrightarrow z_* \quad \text{in } C^{2,\beta}_{\mathrm{loc}}(\R\setminus\{0\}).
\]
For each \(\eps>0\), the sequences also satisfy the uniform boundary Schauder estimates
\[
\|z_n\|_{C^{2,\beta}(\{|X|\ge\eps\})} + \|\Psi_n\|_{C^{2,\beta}(\bar\Omega_n \cap \{|X|\ge\eps\})} \le C_\eps.
\]
Consequently, by identifying the vertical sections \(Y \mapsto z_n(X)Y/z_*(X)\), the stream functions converge as
\[
\Psi_n \longrightarrow \Psi_* \quad \text{in } {C^{2,\beta}\bigl(\{(X,Y):X\in I,\ 0\le Y\le z_*(X)\}\bigr)}
\]
{for every compact interval $I\subset\R\setminus\{0\}$.}
\end{lemma}
\begin{proof}
Fix $\eps>0$, by our assumption $z_*(\eps/2)<h_*$ and the local uniform convergence $z_n\to z_*$, there exist a constant $\delta_\eps>0$ and an integer $N_\eps$ such that
\[
 h_n-z_n(\eps/2)\ge\delta_\eps \qquad \text{for all } n\ge N_\eps.
\]
Each profile $z_n$ is decreasing on $(0,\infty)$, so \eqref{eq:compact-surface-U} gives
\begin{equation}\label{eq:tail-surface-lower}
 U_n(X,z_n(X))\ge k\delta_\eps \qquad \text{for all } X\ge\eps/2 \text{ and } n\ge N_\eps.
\end{equation}
Now set
\[
 c=\min\{k\delta_\eps,\,1/h^*,\,\sqrt\mu\}>0,
 \qquad
 \kappa^2=\frac8{\eps^2}+\|\gamma'\|_{L^\infty(0,1)},
\]
and define
\[
 b(X,Y)=c\tanh\!\left(\frac{2X}{\eps}-1\right)
 \frac{\cosh(\kappa(Y-h^*/2))}{\cosh(\kappa h^*/2)}
 \qquad \text{for } X\ge\eps/2 \text{ and } 0\le Y\le h^*.
\]
On this region, we have $0\le b\le c$. A direct computation shows that
\[
 (\Delta+\gamma'(\Psi_n))b
 =\left[\kappa^2+\gamma'(\Psi_n)
       -\frac8{\eps^2}\operatorname{sech}^2
          \!\left(\frac{2X}{\eps}-1\right)\right]b\ge0.
\]
We now compare $b$ and $U_n$ on the boundary of $\Omega_n\cap\{X>\eps/2\}$ for $n\ge N_\eps$. On the line $\{X=\eps/2\}$, we have $b=0\le U_n$. On the bed $\{Y=0\}$, Lemma~\ref{lem:uniform-bed} gives $U_n(X,0)\ge 1/h^*\ge c\ge b$. On the free surface $\{Y=z_n(X)\}$ with $X\ge\eps/2$, inequality \eqref{eq:tail-surface-lower} gives $U_n\ge k\delta_\eps\ge c\ge b$. Moreover, for each fixed $n$, the far-field limit implies that $\lim_{X\to\infty}\inf_{0\le Y\le z_n(X)}U_n(X,Y)=\min_{[0,1]}\psi_{\mathrm{triv},y}$. We have $\gamma\ge0$, so this minimum equals $\sqrt\mu\ge c$. Together with $b\le c$, this yields $\limsup_{X\to\infty}\sup_{0\le Y\le z_n(X)}(b-U_n)\le0$.

Recall that $U_n$ satisfies $\Delta U_n+\gamma'(\Psi_n)U_n=0$ with $\gamma'(\Psi_n)\le0$. The maximum principle on $\Omega_n\cap\{X>\eps/2\}$ therefore implies that $U_n\ge b$. In particular, for all $n\ge N_\eps$, we obtain
\[
 U_n(X,Y)\ge\frac{c\tanh(1)}{\cosh(\kappa h^*/2)}>0
 \qquad \text{for } X\ge\eps \text{ and } 0\le Y\le z_n(X).
\]
The right-hand side is independent of $n$. By symmetry, the same lower bound holds for $X\le-\eps$.

Apply this argument with $\eps/2$ in place of $\eps$, and then
apply Lemma \ref{lem:conformal-reg} with $L=\eps/2$ and
$\delta=\eps/2$. We obtain the estimate  for the exponent
$\beta_0\in(0,1)$ in   Lemma \ref{lem:conformal-reg},
\begin{equation}\label{eq:znest}
 \|z_n\|_{C^{2,\beta_0}(\{|X|\ge\eps\})}
 +\|\Psi_n\|_{C^{2,\beta_0}
       (\bar\Omega_n\cap\{|X|\ge\eps\})}\le C_\eps.
\end{equation}
 Fix $0<\beta<\beta_0$, the compact
embedding into $C^{2,\beta}$ on bounded intervals, together
with  locally uniform limit in Lemma \ref{lem:surface-compact}, gives
\[
 z_n\longrightarrow z_*
 \quad\mathrm{in~}C^{2,\beta}_{\mathrm{loc}}(\R\setminus\{0\}).
\]
The same uniform $C^{2,\beta_0}$  bounds \eqref{eq:znest} hold for $z_*$.

To specify the identification of the vertical sections, let
$I$ be a closed bounded interval contained in
$\R\setminus\{0\}$. The map
\[
 (X,Y)\longmapsto
 \left(X,\frac{z_n(X)}{z_*(X)}Y\right)
\]
maps the section $0\le Y\le z_*(X)$ onto
$0\le Y\le z_n(X)$ and has uniform $C^{2,\beta_0}$ bounds,
since $z_n,z_*\ge1$. The chain rule and the  estimate \eqref{eq:znest}
give uniform $C^{2,\beta_0}$ bounds for
\[
 \hat\Psi_n=\Psi_n\!\left(X,\frac{z_n(X)}{z_*(X)}Y\right)
 \quad\mathrm{on~}\{(X,Y):X\in I,\ 0\le Y\le z_*(X)\}.
\]
By Lemma~\ref{lem:stream-compact} and using the common Lipschitz bound, we have
\begin{equation*}
	|\hat\Psi_n-\Psi_*|\le|\hat\Psi_n-\Psi_n|+|\Psi_n-\Psi_*|\to0\quad\mathrm{as~}n\to\infty.
\end{equation*}
The compact embedding therefore gives convergence in
$C^{2,\beta}$ on this set,  which completes the proof.
\end{proof}

\subsection[Nontriviality of the limit and far-field behavior]{Nontriviality of the limit and far-field behavior}

\begin{proposition}\label{prop:extreme-tail-extraction}
	Along the subsequence chosen above, the regular waves \((\Psi_n,\alpha_n,z_n)\) converge to a nontrivial limit \((\Psi_*,\alpha_*,z_*)\) which satisfies
	\[
		h_*=1+\frac{\mu}{2\alpha_*},\qquad
		1<z_*(X)<h_*\quad(X\ne0),\qquad
		\lim_{|X|\to\infty}z_*(X)=1.
	\]
	There exists \(\beta\in(0,1)\) such that the limiting free surface \(z_*\) belongs to \(C^{2,\beta}_{\mathrm{loc}}(\mathbb{R}\setminus\{0\})\), and the limiting stream function \(\Psi_*\) belongs to \(C^{2,\beta}_{\mathrm{loc}}(\overline{\Omega}_*\setminus\{(0,h_*)\})\).
	Moreover, away from the crest point \((0,h_*)\), the limiting stream function \(\Psi_*\) satisfies the \(\Delta\Psi_*=-\gamma(\Psi_*)\) in the classical sense, and the free surface conditions hold pointwise up to the boundary.
	The limiting velocity field satisfies \(U_*>0\) in \(\Omega_*\) and \(V_*<0\) in \(\Omega_*\cap\{X>0\}\). Furthermore, the parameter satisfies \(\alpha_*<\alpha_{\mathrm{cr}}\), and the free surface is strictly decreasing, i.e., \(z_*'(X)<0\) for \(X>0\).
	Finally, the free surfaces converge uniformly on \(\mathbb{R}\), and the convergence to the laminar flow \(\psi_{\mathrm{triv}}\) as \(|X|\to\infty\) is uniform with respect to \(n\).
\end{proposition}\begin{proof}
The Theorem \ref{thm:positive-refined} gives
\[
 1<h_*=1+\frac{\mu}{2\alpha_*}\le h^*<d_0.
\]
Interior convergence gives $U_*\ge0$ in $\Omega_*$ and
$V_*\le0$ for $X>0$.

We first prove that $z_*(X)<h_*$ for every $X>0$. If not, the monotonicity of $z_*$ will give an open interval
$I\subset\subset(0,\infty)$  such that  $z_*=h_*$ on $I$.
The local Dirichlet estimates at this flat part of the boundary
give classical regularity of $\Psi_*$ near each point of
$I\times\{h_*\}$. By \eqref{eq:extreme-crest-speed}, we can deduce
$\Psi_{*,Y}=0$ on $I\times\{h_*\}$. Since $\Psi_*=1$ on $I\times\{h_*\}$,
we have
\[
 V_*=V_{*,Y}=0\quad\mathrm{on~}I\times\{h_*\}.
\]
On the other hand, $V_*$ satisfies
\begin{equation*}
	 \Delta V_*+\gamma'(\Psi_*)V_*=0 \quad\mathrm{in~}\Omega_*.
\end{equation*}
If $V_*$ is not identically zero in $\Omega_*\cap\{X>0\}$, the strong maximum principle gives $V_*<0$ in $\Omega_*\cap\{X>0\}$.
The outward normal on $I\times\{h_*\}$ is $(0,1)$, so Hopf's boundary point lemma
gives $V_{*,Y}>0$ there, which contradicts $V_{*,Y}=0$ on $I\times\{h_*\}$. Thus $V_*\equiv0$ in $\Omega_*\cap\{X>0\}$, and symmetry gives the same conclusion on the left.

Every horizontal section of $\Omega_*$ is connected, so
$\Psi_*(X,Y)=\Psi_*(0,Y)$. The laminar equation \eqref{laminar} and
Lemma \ref{lem:bulk-crest} imply that $\Psi_*$ satisfies
\[
 \begin{gathered}
 \Psi_{*,YY}(0,Y)=-\gamma(\Psi_*(0,Y)),\qquad
 \Psi_*(0,0)=0,\\
 \Psi_*(0,h_*)=1,\qquad \Psi_{*,Y}(0,h_*)=0.
 \end{gathered}
\]
Because $\gamma\geq0$,  so  $\Psi_{*,Y}(0,Y)$ is nonnegative and
non-increasing. We claim $\Psi_{*,Y}(0,Y)$ is strictly positive for $Y<h_*$.
If not, assume that $\Psi_{*,Y}(0,Y)$ vanished at some $h_0<h_*$, $\Psi_{*,Y}(0,Y)$ will vanish throughout $[h_0,h_*]$ and  thus $\Psi_*(0,Y)=1$
on $[h_0,h_*]$, the uniqueness for the laminar equation \eqref{laminar}
will contradict $\Psi_*(0,0)=0$.
The surface condition now forces $z_*\equiv h_*$.
The first integral gives
\[
 \Psi_{*,Y}^2(0,Y)=2G(\Psi_*(0,Y))-2G(1),\]
 integrating we obtain
 \[
 h_*=\int_0^1\frac{dp}{\sqrt{2G(p)-2G(1)}}=d_0,
\]
which contradicts $h_*\le h^*<d_0$ in Theorem \ref{thm:positive-refined}.  Hence $z_*(X)<h_*$ for every $X>0$.

Lemma~\ref{lem:local-tail-reg} now gives classical $C^2$ convergence
away from the crest. Thus Bernoulli's law \eqref{bernoulli} holds on the limiting
free surface $z_*$ there. The strong maximum
principle implies $U_*>0$ in $\Omega_*$. The trivial limit was
excluded above, so the strong maximum principle gives $V_*<0$ in $\Omega_*\cap\{X>0\}$. At the same time, \eqref{eq:compact-surface-U} gives
\[
 U_*(X,z_*(X))\ge k(h_*-z_*(X))>0\quad(X>0).
\]
We claim that $z_{*,X}<0$ for every $X>0$, if not, at a point $X=X_0$ where
$z_{*,X}=0$, the kinematic condition \eqref{euler4} gives $V_*=0$.
Differentiating Bernoulli's law \eqref{bernoulli} along the surface  with respect to $X$, we obtain
\[
U_* \frac{d}{dX}\big(U_*(X,z_*(X))\big) + V_* \frac{d}{dX}\big(V_*(X,z_*(X))\big) + \alpha_* z_{*,X}(X) = 0.
\]
Evaluating this identity at $X = X_0$ and using $z_{*,X}(X_0) = 0$, $V_*(X_0,z_*(X_0)) = 0$ and \eqref{euler4}, we find
\[
U_*(X_0, z_*(X_0)) \left[ U_{*,X}(X_0,z_*(X_0)) + z_{*,X}(X_0)U_{*,Y}(X_0,z_*(X_0)) \right] = 0.
\]
Since $U_*(X_0, z_*(X_0)) > 0$ by Lemma~\ref{lem:local-tail-reg}, this implies $U_{*,X}(X_0, z_*(X_0)) = 0$.   \eqref{euler1}  then
gives $V_{*,Y}=-U_{*,X}=0$. The surface has a horizontal
tangent at this point, which contradicts Hopf's boundary point lemma for
$V_*<0$.

We next determine the far-field behavior. On $(0,\infty)$, the function $z_*$ is strictly decreasing and satisfies $1\le z_*<h_*$. Therefore, the limit $d:=\lim_{X\to\infty}z_*(X)$ exists and lies in $[1,h_*)$. {For any $X_j\to+\infty$, set $Z_j(X)=z_*(X_j+X)$ and $\Phi_j(X,y)=\Psi_*(X_j+X,Z_j(X)y)$. For each $A>0$, we have $X_j-A\ge1$ for all sufficiently large $j$. By monotonicity and the bounds \eqref{eq:znest} inherited by the limit, a single diagonal subsequence satisfies $Z_j\to d$ in $C^2([-A,A])$ and $\Phi_j\to\Phi$ in $C^2([-A,A]\times[0,1])$ for every $A>0$. Since $Z_j\ge1$, the chain rule gives convergence of the physical velocities in these coordinates up to both boundaries.} For each fixed $Y\in(0,d)$, we have $\Psi_{*,X}=-V_*>0$, so $\Psi_*(X,Y)$ is bounded and increasing in $X$. Thus, $\Psi_*(X,Y)$ has a finite limit as $X\to\infty$, and every translated limit is independent of $X$. The positive lower bound for $U_*$ on the tail then shows that this limit is the strictly increasing laminar flow $\psi_{\mathrm{triv}}(Y;d)$.

{The flow force may be evaluated on vertical sections since $(P_n+U_n^2,U_nV_n)$ is divergence free and has zero normal flux on the bed and free surface.}
{Passing to the limit first as $n\to\infty$ at a fixed section $X>0$ and then as $X\to\infty$ in Bernoulli's law \eqref{bernoulli} and the flow force identity, we find that
$\hat\psi(y):=\psi_{\mathrm{triv}}(dy;d)$ satisfies \eqref{hatpsi} with
$\alpha=\alpha_*$ and $\hat S(d)=\hat S(1)$.
Since $\alpha_{\mathrm{cr}}/2\leq\alpha_n\leq\alpha_{\mathrm{cr}}$ and
$\alpha_n\to\alpha_*$, we have $0<\alpha_*\leq\alpha_{\mathrm{cr}}$.
Thus \eqref{laminar4} and \cite[Lemma~6.2]{ChuWangZhang2026} give
$d=1$ and $\hat\psi=\psi_{\mathrm{triv}}$.}
Since $z_*'<0$, we also have $z_*(X)>1$ for every finite $X$.

The free surface profiles decay to the asymptotic depth $d=1$ uniformly in $n$. Indeed, by the monotonicity of $z_n$ on $\R^+$,
\[
\sup_{X\ge R}\big(z_n(X)-1\big) = z_n(R)-1.
\]
Given any $\eps>0$, we first choose $R>0$ such that $z_*(R)-1 < \eps/2$, and then exploit the pointwise convergence $z_n(R) \to z_*(R)$ to ensure that $z_n(R)-1 < \eps$ for all sufficiently large $n$. For those finitely many indices \(n\) which do not yet satisfy the tail estimate, we can enlarge \(R\) further to ensure the estimate holds. By even symmetry, this can control both tails, yielding
\[
 \sup_{|X|\ge R} |z_n(X)-z_*(X)| < \eps \quad \text{for all } n.
\]
Combining this with the locally uniform convergence on the compact interval \([-R,R]\) from Lemma \ref{lem:surface-compact}, we can conclude that \(z_n \to z_*\) uniformly on \(\R\).

The map $(X,y)\mapsto(X,z_n(X)y)$ takes the fixed strip $\overline{\mathcal R}$ onto $\overline\Omega_n$, see \cite{matssiam} for more details. We claim that $(\Psi_n,U_n,V_n)$ converges in these coordinates to $(\psi_{\mathrm{triv}},\psi_{\mathrm{triv},y},0)$ uniformly in $n$ and $y\in[0,1]$ as $|X|\to\infty$. If not, by symmetry  there exist a constant $\varepsilon_0>0$, indices $n_k\in\N$, and points $(X_k,y_k)\in(0,\infty)\times[0,1]$ with $X_k\to+\infty$ such that
\begin{equation}\label{eq:tail-contra}
 \bigl|\Psi_{n_k}(X_k,Y_k)-\psi_{\mathrm{triv}}(y_k)\bigr|
 +\bigl|U_{n_k}(X_k,Y_k)-\psi_{\mathrm{triv},y}(y_k)\bigr|
 +\bigl|V_{n_k}(X_k,Y_k)\bigr|
 \ge\varepsilon_0,
\end{equation}
where $Y_k:=z_{n_k}(X_k)y_k$.  Each fixed wave already approaches the laminar flow at infinity, so $n_k\to\infty$. We shift the horizontal variable by $X_k$ in these strip coordinates. The free surfaces $Y=z_n$ tend to $1$ uniformly in $n$ as $|X|\to\infty$, and Lemma~\ref{lem:local-tail-reg} gives the uniform $C^{2,\beta_0}$ bounds \eqref{eq:znest} on the tail. Therefore, a subsequence of the shifted surfaces $z_{n_k}(X_k+\cdot)$ converges to $1$ in $C^2_{\mathrm{loc}}(\R)$, and the shifted stream functions converge in $C^2_{\mathrm{loc}}(\overline{\mathcal R})$ to a bounded function $\Psi_\infty$. It satisfies \begin{equation*}
	\begin{cases}
		\Delta\Psi_\infty=-\gamma(\Psi_\infty)\quad&\mathrm{in~}\mathcal R,\\
		\Psi_\infty=0&\mathrm{on~}y=0,\\
		\Psi_\infty=1&\mathrm{on~}y=1.
	\end{cases}
\end{equation*}

Define the difference function $Z:=\Psi_\infty-\psi_{\mathrm{triv}}$ on $\mathcal R$. By the mean value theorem, we find that $Z$ satisfies  $\Delta Z+c(X,y)Z=0$ in $\mathcal R$ with
\[
c(X,y)=\int_0^1 \gamma'\bigl(t\Psi_\infty(X,y)+(1-t)\psi_{\mathrm{triv}}(y)\bigr)\,dt\le 0.
\]
{Since $Z$ is bounded and vanishes on $y=0,1$, we may compare it with
the positive harmonic function
\[
 b_\varepsilon(X,y)=\varepsilon\cosh X\cos(y-1/2),
 \qquad \varepsilon>0.
\]
For every sufficiently large $R$, $b_\varepsilon\ge |Z|$ on the
vertical sides of $(-R,R)\times(0,1)$. Since $c\le0$,
$(\Delta+c)(\pm Z-b_\varepsilon)=-c\,b_\varepsilon\ge0$.
The maximum principle gives $|Z|\le b_\varepsilon$ throughout the
rectangle. Letting $R\to\infty$ and then $\varepsilon\downarrow0$
yields $Z\equiv0$, so $\Psi_\infty=\psi_{\mathrm{triv}}$.}
Hence the shifted stream functions converge to $\psi_{\mathrm{triv}}$ in $C^2_{\mathrm{loc}}(\overline{\mathcal R})$, and the shifted surfaces $z_{n_k}(X_k+\cdot)$ converge to $1$ in $C^2_{\mathrm{loc}}(\R)$. By the chain rule, the physical velocity $(U_{n_k},V_{n_k})$ in these shifted coordinates converges locally uniformly to $(\psi_{\mathrm{triv},y},0)$ on $\overline{\mathcal R}$. In particular, $(\Psi_{n_k},U_{n_k},V_{n_k})$ converges uniformly to $(\psi_{\mathrm{triv}},\psi_{\mathrm{triv},y},0)$ on the compact segment $\{0\}\times[0,1]$. The point $(0,y_k)$ lies on this segment and corresponds to $(X_k,Y_k)$ in physical coordinates. Therefore, the left-hand side of \eqref{eq:tail-contra} tends to $0$ as $k\to\infty$, which contradicts \eqref{eq:tail-contra}.  The same translation argument applied to $\Psi_*$ shows that the limiting extreme wave also recovers the  shear flow $\psi_{\mathrm{triv}}$ as $|X|\to\infty$.

Finally, we prove that $\alpha_*<\alpha_{\mathrm{cr}}$. To do this, we fix $0<M<N$.  {Apply \cite[(6.17)]{ChuWangZhang2026} first to each regular wave between the physical sections $X=M$ and $X=N$. Since $U_n>0$ and $\eta_{n,y}>0$ throughout, the identity holds for every such pair of sections. On their upward-oriented preimages, $dY=|H_n^\prime|\,ds$, while $dX=\eta_{n,y}\,dx$ on $\Gamma$. Dropping the nonnegative bulk integral in \cite[(6.15)--(6.17)]{ChuWangZhang2026}, we pass to the limit in the boundary integrals at fixed $M,N$ by Lemma~\ref{lem:local-tail-reg}.} In physical coordinates, the far-field limit implies that the boundary integral on $\{X=N\}$ tends to $0$ as $N\to\infty$. Therefore,  we obtain
\begin{align*}
 \left(1-\frac{\alpha_*}{\alpha_{\mathrm{cr}}}\right)
 \int_M^N(z_*-1)\,dX
 &\ge -\int_0^{z_*(M)}U_*(M,Y)V_*(M,Y)\\
 &\qquad\times\left(
   \int_0^{\Psi_*(M,Y)}
   \frac{dp}{[\mu+2G(p)-2G(1)]^{3/2}}
   \right)dY+o(1)
\end{align*}
as $N\to\infty$. On the vertical segment $\{X=M,\ 0<Y<z_*(M)\}$, we have $U_*>0$, $V_*<0$, and $0<\Psi_*<1$. Thus, the integral on the right-hand side is a strictly positive constant that does not depend on $N$. Consequently, the right-hand side is strictly positive for all sufficiently large $N$. On the other hand, we have $z_*>1$ on $\R$. If $\alpha_*\ge\alpha_{\mathrm{cr}}$, then the left-hand side is nonpositive for all $N>M$. This contradiction implies that $\alpha_*<\alpha_{\mathrm{cr}}$.
\end{proof}

\subsection[Existence of an extreme solitary wave]{Existence of an extreme solitary wave}

\begin{theorem}\label{thm:extreme-positive}
	Let \(s_n\to\infty\) and let \((\phi_n,w_n,\alpha_n)=(\phi,w,\alpha)(s_n)\) be a sequence on \(\mathscr C\). Then there exists a subsequence converging to a nontrivial extreme solitary wave \((\Psi_*,z_*,\alpha_*)\) satisfying the following properties:
	\begin{enumerate}[label=\textup{(\roman*)}]
		\item  The surface \(z_*\) is a global even graph, strictly decreasing for \(X>0\), and $z_*(X)\to1$ as \(|X|\to\infty\).
		\item  The wave is \(C^2\) away from its unique stagnation point \((0,h_*)\), where the velocity vanishes continuously.
		\item  The parameter \(\alpha_*\) satisfies
		\begin{equation}\label{eq:extreme-parameter-range}
			\frac{\mu}{2(h^*-1)}<\alpha_*<\alpha_{\mathrm{cr}},\qquad
			\frac{\mu}{2\alpha_{\mathrm{cr}}}
			<h_*-1=\frac{\mu}{2\alpha_*}<h^*-1.
		\end{equation}
		\item The free surfaces converge uniformly on \(\R\) and in \(C^{2,\beta}_{\mathrm{loc}}(\R\setminus\{0\})\) for some \(\beta>0\). The constant extensions of $\Psi_n$ converge locally uniformly on $\mathbb R^2$. In the fluid interior and up to the flat bed, the original stream functions converge locally in $C^2$. {Over each compact interval $I\subset\R\setminus\{0\}$,} they also converge in $C^2$ up to the free surface from the fluid side, after identifying the vertical sections as in Lemma~\ref{lem:local-tail-reg}. The prescribed far-field velocity profile is recovered uniformly along the subsequence.
	\end{enumerate}
\end{theorem}\begin{proof}
Lemmas~\ref{lem:surface-compact} and~\ref{lem:local-tail-reg} and
Proposition~\ref{prop:extreme-tail-extraction} give the limiting wave
and the stated convergence properties.
	Lemma \ref{lem:uniform-bed}, interior positivity of $U_*$ and \eqref{eq:compact-surface-U} rule out any other stagnation point.

We now take the limit as $n\to\infty$ in the identity \eqref{eq:general-square} from Lemma~\ref{lem:general-square}. We have $\alpha_n\to\alpha_*$ and $h_n\to h_*\le h^*<d_0$. For every $Y\in(0,h_*)$, the interior convergence gives $\Psi_n(0,Y)\to\Psi_*(0,Y)$ and $\Psi_{n,Y}(0,Y)\to\Psi_{*,Y}(0,Y)$. By the uniform velocity bound $|\nabla\Psi_n|\le C$ and the dominated convergence theorem, we obtain
\begin{align*}
	\alpha_*(h_*-1)^2
	&=\int_1^{h_*}[\mu-\lambda(t)]\,dt\\
	&\quad+\int_0^{h_*}\left[
	\Psi_{*,Y}(0,Y)
	-\sqrt{\lambda(h_*)+2G(\Psi_*(0,Y))-2G(1)}\right]^2dY.
\end{align*}
We have $h_*\le h^*<d_0$, so $\lambda(h_*)>0$. As $Y\uparrow h_*$, we have $\Psi_*(0,Y)\to 1$, and Lemma~\ref{lem:bulk-crest} gives $\Psi_{*,Y}(0,Y)\to 0$. Hence the integrand in the second integral is continuous on $(0,h_*)$ and tends to $\lambda(h_*)>0$ as $Y\uparrow h_*$. Therefore, the second integral is strictly positive. We also have $2\alpha_*(h_*-1)=\mu$, which gives $J(h_*)<0$. The strict monotonicity of $J$ and the equality $J(h^*)=0$ then imply that $h_*<h^*$. Together with $\alpha_*<\alpha_{\mathrm{cr}}$, this inequality proves \eqref{eq:extreme-parameter-range}.
\end{proof}

\begin{corollary}\label{cor:large-parameter-gap}
	There exist  $s_0>0$ and $\eps>0$ such that  for $s\ge s_0$, we have
	\[
	\frac{\mu}{2(h^*-1)}+\eps
	\le\alpha(s)\le\alpha_{\mathrm{cr}}-\eps,\qquad
	\frac{\mu}{2\alpha_{\mathrm{cr}}}+\eps
	\le\|w(s)\|_\infty\le h^*-1-\eps.
	\]
\end{corollary}
\begin{proof}
	Suppose that the claim is false. Then for each integer $n\ge1$, there exists $s_n\ge n$ at which one of the inequalities does not hold for $\eps=1/n$. We pass to a subsequence along which the same inequality fails for every $n$. Here $s_n\to\infty$, so Theorem~\ref{thm:extreme-positive} yields a further subsequence that converges to an extreme solitary wave. Along this subsequence, the gravity parameter $\alpha$ and crest height  $h$ tend to their limiting values $\alpha_*$ and $h_*$. We let $n\to\infty$ in that inequality. Then $\alpha_*$ and $h_*$ violate \eqref{eq:extreme-parameter-range}, which is a contradiction.
\end{proof}

\begin{remark}
	The compactness result only establishes the convergence of some subsequence. It does not assert the uniqueness of the extreme limit or the convergence of the entire branch. Along the approximating sequence, the fact that \(q_n\to0\) alone does not guarantee \(\sigma(w_n,\alpha_n)\to0\), because the definition of \(\sigma\) also involves the conformal factor.
\end{remark}

\section[The $120^\circ$ Crest Angle]{The $120^\circ$ Crest Angle}\label{sec:crest-angle}

\subsection{Local classification of the extreme crest}
\label{subsec:crest-classification}

We now apply the local classification of Varvaruca and Weiss \cite{VW} to the extreme solitary water wave given in Theorem~\ref{thm:extreme-positive}.
\begin{lemma}
	\label{lem:crest-variational}
	Let $(\Psi_*,z_*,\alpha_*)$ be an extreme wave obtained in
	Theorem~\ref{thm:extreme-positive}, and write $h_*=z_*(0)$.
	In coordinates $x_1=X$, $x_2=h_*-Y$, we set
	\[
	u(x)=\frac{1-\Psi_*(X,Y)}{\sqrt{2\alpha_*}}
	\quad\mathrm{in~}\Omega_*,\qquad u=0\quad\mathrm{in~}\{Y\ge z_*(X)\},
	\]
	then $u$ is a weak solution in the sense of \cite[Definition 3.2]{VW}
	in a sufficiently small ball $B_R$ centered at the origin, and satisfies
	\[
	\begin{gathered}
		\Delta u=-f(u)\quad\mathrm{in~}\{u>0\},\qquad
		|\nabla u|^2=x_2\quad\mathrm{on~}\partial\{u>0\}\setminus\{0\},\\
		f(t)=-\frac{\gamma(1-\sqrt{2\alpha_*}\,t)}{\sqrt{2\alpha_*}}.
	\end{gathered}
	\]
	Moreover, the following Bernstein estimates hold
	\begin{equation}\label{eq:crest-vertical-bernstein}
		|\nabla u(x)|^2\le Cx_2^+,
		\qquad 0\le u(x)\le C(x_2^+)^{3/2}.
	\end{equation}
\end{lemma}
\begin{proof}
	Choose a ball centered at the origin with $R>0$ so that $B_R$ does not touch the bed. We have
\[
 \{u>0\}\cap B_R
 =\{x\in B_R:x_2>h_*-z_*(x_1)\}.
\]
In particular, $u=0$ for $x_2\le0$.
Lemma~\ref{lem:bulk-crest} gives the first inequality in \eqref{eq:crest-vertical-bernstein}. Integrating $u_{x_2}$ from the
free surface we obtain the second one in \eqref{eq:crest-vertical-bernstein}. The equation and boundary condition
follow directly from those for $\Psi_*$. By
Lemma~\ref{lem:local-tail-reg}, the free surface is $C^2$ away from the origin, and $u$ is $C^2$ up to this part of the surface from the fluid side.

By the extension in Lemma~\ref{lem:stream-compact}, we have $u\in W^{1,\infty}(B_R)$, and we take a test function $\varphi\in C_c^1(B_R;\mathbb R^2)$. For every sufficiently small $r>0$, the circle $\partial B_r$ meets the free surface transversely. This transversality holds because \(z_*\) is even and \(z_{*,X}\le0\) for \(X>0\), which implies that the squared distance from the origin has a strictly positive derivative along each half of the free surface when one parametrizes by \(|X|\).

We now verify the variational identity in \cite[Definition~3.1]{VW}. We integrate by parts in $\{u>0\}\cap(B_R\setminus\overline B_r)$ and obtain
\[
\begin{aligned}
 &\int_{B_R\setminus\overline B_r}
 \bigg[
 \left(|\nabla u|^2-2\int_0^u f(t)\,dt
       +x_2\chi_{\{u>0\}}\right)\operatorname{div}\varphi\\
 &\hspace{30mm}
 -2\nabla u\cdot D\varphi\,\nabla u
 +\chi_{\{u>0\}}\varphi_2
 \bigg]\,dx=E_r.
\end{aligned}
\]
On the free surface, we have $u=0$, $|\nabla u|^2=x_2$, and $\nabla u=-|\nabla u|\nu$, where $\nu$ is the outward unit normal. Hence the boundary term there equals $(x_2-|\nabla u|^2)\varphi\cdot\nu=0$. Thus $E_r$ consists only of the boundary integral on $\partial B_r\cap\{u>0\}$. The function $f$ is bounded near $0$. By \eqref{eq:crest-vertical-bernstein}, we have
\[
 |E_r|
 \le C\|\varphi\|_\infty
 \int_{\partial B_r\cap\{u>0\}}
       (|\nabla u|^2+u+x_2)\,ds
 \le C\|\varphi\|_\infty r^2.
\]
As $r\downarrow0$, we have $E_r\to0$, which proves this identity. Moreover, the free surface is locally $C^{2,\beta}$ away from the origin, so \cite[Definition~3.2]{VW} applies.
\end{proof}

\begin{theorem}
\label{thm:crest-dichotomy}
Every extreme solitary wave obtained in
Theorem~\ref{thm:extreme-positive} has precisely one of the following
two crest asymptotics:
\begin{align}
 &h_*-z_*(X)=\frac{|X|}{\sqrt3}+o(|X|),
 &&X\to0,
 \label{eq:stokes-crest-asymptotic}\\
 &h_*-z_*(X)=o(|X|),
 &&X\to0.
 \label{eq:flat-crest-asymptotic}
\end{align}
where \eqref{eq:stokes-crest-asymptotic} implies a $120^\circ$ corner and \eqref{eq:flat-crest-asymptotic} implies an isolated
stagnation point with a horizontal tangent. Horizontal cusps and
vertical cusps do not occur in this class.

In the coordinates and normalization of
Lemma~\ref{lem:crest-variational}, the rescalings
$u_r(x)=r^{-3/2}u(rx)$ converge, as $r\downarrow0$, locally uniformly
and strongly in $W^{1,2}_{\rm loc}(\mathbb R^2)$.
In case \eqref{eq:stokes-crest-asymptotic} their limit is the Stokes
corner flow
\begin{equation}\label{eq:normalized-stokes-blowup}
 u_0(\rho\sin\vartheta,\rho\cos\vartheta)
 =\begin{cases}
 \dfrac{\sqrt2}{3}\rho^{3/2}\cos(3\vartheta/2),
     & |\vartheta|<\pi/3,\\
 0,  & |\vartheta|\ge\pi/3,
 \end{cases}
\end{equation}
whereas in case \eqref{eq:flat-crest-asymptotic} their limit is zero.
\end{theorem}
\begin{proof}
Lemma~\ref{lem:crest-variational} verifies the weak-solution and
Bernstein bound hypotheses of \cite[Theorems 4.5 and 4.6]{VW}.
Near the origin, the free boundary is a graph and can be parametrized continuously and
injectively by
\[
 \sigma(t)=(t,h_*-z_*(t)).
\]
It is easy to verify that the first component of $\sigma(t)$ changes sign at $t=0$. Therefore the horizontal
cusp alternative in \cite[Theorem 4.6(iii)]{VW} can never occur. The remaining alternatives of that theorem give
\eqref{eq:stokes-crest-asymptotic} and
\eqref{eq:flat-crest-asymptotic}.
The uniqueness and convergence of the corresponding blow-up follow from \cite[Theorem 4.5 and its proof]{VW}. The weighted perimeter
bound appearing there follows from the weak-solution property and
\eqref{eq:crest-vertical-bernstein}, by \cite[Remark 3.3(ii)]{VW}. Finally, the stagnation point is isolated by Theorem~\ref{thm:extreme-positive}.
\end{proof}

\subsection{Excluding a horizontal-tangent crest}
\label{subsec:positive-flat-exclusion}

We now rule out \eqref{eq:flat-crest-asymptotic}. We first state the
harmonic measure estimate from \cite[Lemma 2.2]{Kalaj} that will be
used in the proof.

\begin{lemma}
	\label{lem:rectifiable-harmonic-measure}
	Let $D$ be a bounded Jordan domain with rectifiable boundary with $\mathcal{H}^1(\partial D)\leq L$, and let $Z\in D$ satisfy
	$\operatorname{dist}(Z,\partial D)\ge\delta>0$.
	For every $\varepsilon>0$, there exists $\ell_0>0$, depending only
	on $\varepsilon$, $L$ and $\delta$, such that every Borel set
	$E\subset\partial D$ satisfies
	\[
	\mathcal H^1(E)<\ell_0\quad\Longrightarrow\quad
	\omega_D^Z(E)<\varepsilon.
	\]
	Here $\omega_D^Z$ denotes harmonic measure with total mass one,
	and $\mathcal H^1$ is one-dimensional Hausdorff measure.
\end{lemma}
\begin{proof}
	This follows from the conformal case of \cite[Lemma~2.2]{Kalaj} after a scaling. Set $C_1=2\pi/(3\sqrt3)$, and apply that lemma with $K=1$ to a conformal map from the unit disk onto $(C_1/\delta)(D-Z)$ that maps $0$ to $0$. The resulting domain contains $B(0,C_1)$, its boundary length is at most $C_1L/\delta$, and the image of $E$ has length $(C_1/\delta)\mathcal H^1(E)$. The conclusion follows because the measure used in that lemma has total mass $2\pi$.
\end{proof}

\begin{lemma}
	\label{lem:positive-no-flat}
	Let $(\Psi_*,z_*,\alpha_*)$ be an extreme wave obtained in
	Theorem~\ref{thm:extreme-positive}, and let $u$ and $f$ be defined
	as in Lemma~\ref{lem:crest-variational}, with $h_*=z_*(0)$. Then
	\[
	h_*-z_*(X)=o(|X|)\qquad\text{as }X\to0
	\]
	cannot occur.
\end{lemma}

\begin{proof}
Write $x=x_1$, $t=x_2$, $Z=(x,t)$, and $d(x)=h_*-z_*(x)$, and suppose for the sake of contradiction that $d(x)=o(\vert x\vert)$ as $x\to 0$.
By Theorem~\ref{thm:extreme-positive} and Proposition~\ref{prop:extreme-tail-extraction}, the profile depth $d$ is even and continuous on $\mathbb{R}$ with $d(0)=0$ and $d'(x)>0$ for all $x>0$, while the rescaled stream function $u$ is even in $x$ and satisfies near the origin the free boundary system
\begin{equation}\label{eq:upde}
\begin{gathered}
	\Delta u=-f(u),\qquad u_t>0
	\quad\text{in }\{t>d(x)\},\\
	u_x<0\quad\text{for }x>0,\ t>d(x),\qquad
	u=0,\quad |\nabla u|^2=d(x)
	\quad\text{on }\{t=d(x)\}.
\end{gathered}
\end{equation}
Moreover, the assumption $\gamma'\le 0$ ensures that $f'(s)=\gamma'(1-\sqrt{2\alpha_*}\,s)\le 0$, and Lemma~\ref{lem:crest-variational} gives the local gradient estimate
\begin{equation}\label{eq:positive-local-speed}
	|\nabla u(Z)|\le C|Z|^{1/2}.
\end{equation}

Since the zero extension of $u$ is locally Lipschitz  and the vorticity function  $\gamma$ is real-analytic, the  coefficient $f'(u)\in C^{0,\beta}$ in a neighborhood of the origin.
On a sufficiently small disk $B$ centered at the origin, the linear Dirichlet problem
\[(\Delta+f'(u))\varrho=0\quad\text{in }B, \qquad \varrho=1\quad\text{on }\partial B,\]
admits by the maximum principle and standard Schauder theory a unique positive solution $\varrho\in C^{2,\beta}(\bar B)$ that inherits the even symmetry $\varrho(-x,t)=\varrho(x,t)$ from $u$.
Upon rescaling $\varrho$ by a positive multiplicative constant so that $\varrho(0,0)=1$, the Harnack inequality, the interior Schauder estimates, and the oddness of $\varrho_x$ with respect to $x$ yield
\begin{equation}\label{eq:positive-ground-state}
	C^{-1}\le\varrho\le C,\qquad
	|\nabla\varrho|+|D^2\varrho|\le C,\qquad
	|\varrho_x(x,t)|\le C|x|.
\end{equation}
In view of the asymptotic flatness $d(x)=o(\vert x\vert)$ as $x\to 0$, we may select $R_0>0$ sufficiently small such that $d(R)<R$ for all $0<R\le R_0$ and the closure of the truncated fluid domain
\[D := \{(x,t) \in \mathbb{R}^2 : \vert x\vert < R_0, \ d(x) < t < 2R_0\}\]
is strictly contained in $B$.

Differentiating the interior equation $\Delta u=-f(u)$ in \eqref{eq:upde} with respect to $x$ yields $(\Delta+f'(u))u_x=0$, which combines with $(\Delta+f'(u))\varrho=0$ to give the divergence-free identity
\[\operatorname{div}\bigl(\varrho^2\nabla(u_x/\varrho)\bigr)=0\quad\text{in }D.\]
Because $D$ is simply connected, there exists a real-valued stream  function $A$ corresponding to the field  $\varrho^2\nabla(u_x/\varrho)$ on $D$ defined up to an additive constant by the first-order system
\begin{equation}\label{eq:positive-conjugate}
	A_x=\varrho u_{xt}-u_x\varrho_t,
	\qquad
	A_t=-\varrho u_{xx}+u_x\varrho_x.
\end{equation}
To eliminate the second-order derivatives of $u$, we introduce the function $R:=A-\varrho u_t$, whose partial derivatives  are
\begin{equation}\label{eq:positive-remainder-gradient}
	\begin{split}
		R_x&=-u_x\varrho_t-u_t\varrho_x,\\
		R_t&=\varrho f(u)+u_x\varrho_x-u_t\varrho_t.
	\end{split}
\end{equation}
By virtue of \eqref{eq:positive-local-speed} and \eqref{eq:positive-ground-state}, both $R_x$ and $R_t$ are uniformly bounded on $D$.
Since $d$ is even and strictly increasing on $(0,R_0)$, for every point $Z=(x,t)\in D$ the horizontal line segment connecting $(0,t)$ to $(x,t)$ lies entirely within $D$.
Integrating $\nabla R$ along the vertical axis $\{x=0\}$ and subsequently along this horizontal segment shows that $R(Z)$ converges to a finite limit as $Z\to 0$; we normalize the primitive $A$ by choosing its additive constant so that $\lim_{Z\to 0}R(Z)=0$.
Integrating \eqref{eq:positive-remainder-gradient} from the origin along the same piecewise linear path and invoking \eqref{eq:positive-local-speed} then yields the pointwise bounds
\begin{equation}\label{eq:positive-remainder-size}
	|R(Z)|\le C|Z|,
	\qquad
	|A(Z)|\le C|Z|^{1/2}\qquad\text{for all }Z\in D,
\end{equation}
while the symmetry of $u$ and $\varrho$ in \eqref{eq:positive-conjugate} implies that $A$ is even in $x$.

On the right half-domain $D\cap\{x>0\}$, it is easy to check that the positive function $-u_x$ satisfies the homogeneous linear elliptic equation $(\Delta+f'(u))(-u_x)=0$ and vanishes  along the symmetry axis $\{x=0\}$.
Applying Hopf's boundary point lemma along $\{x=0\}$ gives $u_{xx}(0,t)<0$, and hence
\[A_t(0,t)=-\varrho(0,t)u_{xx}(0,t)>0\quad\text{for all }t\in(0,2R_0).\]
Since $A(0,t)\to 0$ as $t\downarrow 0$, integrating $A_t(0,\cdot)$ from $0$ to $t$ ensures that $A(0,t)>0$ along the entire vertical axis $\{x=0\}\cap D$.
Since \(u_x<0\) for \(x>0\), \(u_x>0\) for \(x<0\), and \(A/\varrho>0\) on \(\{x=0\}\cap D\), the vector field \((A/\varrho,u_x)\) never intersects the negative real half-line on \(D\). This allows us to introduce the continuous polar representation
\[\left(\frac{A}{\varrho},u_x\right) =e^\ell(\cos\theta,\sin\theta), \qquad -\pi<\theta<\pi,\] under the normalization \(\theta(0,t)=0\).
Differentiating the polar identity and substituting \eqref{eq:positive-conjugate} we obtain the following relations
\[\ell_x-\theta_t=E_1,\qquad \ell_t+\theta_x=E_2\quad\text{in }D,\]
where
\[E_1=-\frac{\varrho_x\cos(2\theta)+\varrho_t\sin(2\theta)}{\varrho}, \qquad E_2=\frac{\varrho_x\sin(2\theta)-\varrho_t\cos(2\theta)}{\varrho}.\]
$E_1$ and $E_2$ satisfy the uniform bound
\[E_1^2+E_2^2=\frac{\vert\nabla\varrho\vert^2}{\varrho^2}\le C\quad\text{in }D\]
by the estimates in \eqref{eq:positive-ground-state}.

Extending \(E_1\) and \(E_2\) by zero to \(B\setminus D\), we consider the Poisson equations
\[
 \Delta w_1=E_1,\qquad \Delta w_2=E_2 \quad \text{in } B
\]
subject to vanishing boundary conditions on \(\partial B\). Since $E_j\in L^\infty(B)$, the $L^4$ estimate for the Poisson equation on a disk and Morrey's inequality give $w_j\in W^{2,4}(B)\subset C^{1,1/2}(\bar B)$; see \cite[Chapter~9]{Ts}. Set
\[
 v_j(Z)=w_j(Z)-\nabla w_j(0)\cdot Z,\qquad j=1,2.
\]
Then $\Delta v_j=E_j$ in $B$ and $\nabla v_j(0)=0$.
Defining the functions $P$ and $\vartheta$ by
\[P:=\ell-v_{1,x}-v_{2,t}, \qquad \vartheta:=\theta-v_{2,x}+v_{1,t},\]
we verify directly that their weak derivatives satisfy $P_x-\vartheta_t=E_1-\Delta v_1=0$ and $P_t+\vartheta_x=E_2-\Delta v_2=0$ in $D$.
Consequently, $P$ and $\vartheta$ are classical harmonic conjugates in $D$ satisfying the Cauchy--Riemann equations
\begin{equation}\label{eq:positive-real-system}
	P_x=\vartheta_t,\qquad P_t=-\vartheta_x\quad\text{in }D.
\end{equation}
Moreover, $\vartheta$ is uniformly bounded on $D$ and satisfies $\lim_{Z\to 0}(\vartheta(Z)-\theta(Z))=0$. By \eqref{eq:positive-local-speed} and \eqref{eq:positive-remainder-size}, we have $e^\ell=|(A/\varrho,u_x)|\le C|Z|^{1/2}$ on $D$. We take the logarithm of this bound and obtain
\begin{equation}\label{eq:positive-log-upper}
	P(Z)\le \frac{1}{2}\log|Z|+C\quad\text{for all }Z\in D.
\end{equation}

For $x\ne0$, all derivatives on the free surface are taken from the fluid side. On each closed surface arc away from the crest, $u$ is $C^2$ up to the surface, and \eqref{eq:positive-remainder-gradient} gives a $C^1$ trace for $R$.
We next determine the boundary behavior of $\vartheta$ on the free surface $\{t=d(x)\}$. On this surface, we have the Dirichlet condition $u(x,d(x))=0$ and the Bernoulli condition $|\nabla u|^2=d(x)$. Moreover, continuity from the fluid gives $u_t\ge0$. We differentiate $u(x,d(x))=0$ with respect to $x$ and solve these conditions for $u_x$ and $u_t$. This gives
\[
 u_x(x,d(x))=-d'(x)u_t(x,d(x)),
 \qquad
 u_t(x,d(x))=\frac{\sqrt{d(x)}}{\sqrt{1+d'(x)^2}}.
\]
We now differentiate $R(x,d(x))$, by \eqref{eq:positive-remainder-gradient} and the surface formulas for $u_x$ and $u_t$, we have
\[
 \frac{d}{dx}R(x,d(x))
 =f(0)\varrho(x,d(x))d'(x)
  -u_t(x,d(x))\bigl(1+d'(x)^2\bigr)\varrho_x(x,d(x)).
\]
Here $u_t(x,d(x))\bigl(1+d'(x)^2\bigr)=\sqrt{d(x)}\sqrt{1+d'(x)^2}$. Fix $0<a<x<R_0$. We integrate this identity over $[a,x]$ and let $a\downarrow0$. By \eqref{eq:positive-remainder-size}, we have $R(a,d(a))\to0$. Moreover, $d'\ge0$ and $d(a)\to0$, so $\int_a^x d'(s)\,ds=d(x)-d(a)\to d(x)$ and $d(s)\le d(x)$ for all $s\in[0,x]$. We apply \eqref{eq:positive-ground-state} and obtain
\begin{align*}
	|R(x,d(x))|
	&\le Cd(x)
	+C\sqrt{d(x)}
	\int_0^x s\sqrt{1+d'(s)^2}\,ds\\
	&\le Cd(x)
	+C\sqrt{d(x)}\bigl(x^2+xd(x)\bigr).
\end{align*}
In the second inequality, we use $\sqrt{1+d'(s)^2}\le 1+d'(s)$ and $s\le x$ on $[0,x]$.
Plugging $A=\varrho u_t+R$ into the vector $(A/\varrho,u_x)$ along $\{t=d(x),\,0<x<R_0\}$ we obtain  the decomposition
\begin{gather*}
	\left(\frac{A}{\varrho},u_x\right)\bigl(x,d(x)\bigr)
	=\sqrt{d(x)}\left[
	\frac{(1,-d'(x))}{\sqrt{1+d'(x)^2}}
	+\left(\frac{R(x,d(x))}{\varrho(x,d(x))\sqrt{d(x)}},0\right)
	\right],\\
	\left|\frac{R(x,d(x))}{\varrho(x,d(x))\sqrt{d(x)}}\right|
	\le C\bigl(\sqrt{d(x)}+x^2\bigr)\longrightarrow 0
	\qquad\text{as }x\downarrow 0.
\end{gather*}
The leading vector in brackets has unit length and argument $-\arctan d'(x)$. Since the remainder tends to zero as $x\downarrow0$, we obtain
\[\theta(x,d(x))+\arctan d'(x)\to 0 \qquad\text{as }x\downarrow 0,\]
and the identical limit as $x\uparrow 0$ holds by odd symmetry.
Because $\vartheta-\theta$ vanishes continuously at the origin, for every $R\in(0,R_0)$ there exists $\varepsilon_R>0$ with $\lim_{R\downarrow 0}\varepsilon_R=0$ such that
\begin{equation}\label{eq:positive-phase-trace}
	\bigl|\vartheta(x,d(x))+\arctan d'(x)\bigr|
	\le\varepsilon_R
	\qquad\text{for all }0<|x|<R.
\end{equation}

For each $R\in(0,R_0)$, consider the rescaled subdomain
\[D_R:=\{(x,t)\in\mathbb{R}^2:\vert x\vert<R,\ d(x)<t<2R\},\]
whose perimeter is bounded by the monotonicity of $d$ on $(0,R)$ according to
\[\operatorname{length}(\partial D_R) \le \bigl(2R+2d(R)\bigr)+\bigl(4R-2d(R)\bigr)+2R=8R.\]
Given any slope threshold $\varepsilon>0$, let $E_{\varepsilon,R}:=\{(x,d(x)):0<\vert x\vert<R,\,\vert d'(x)\vert>\varepsilon\}$ denote the steep portion of the free surface.
Chebyshev's inequality combined with the flatness hypothesis $d(R)=o(R)$ implies that its one-dimensional Hausdorff measure satisfies
\begin{equation}\label{eq:constant-bad-slopes}
	\mathcal{H}^1(E_{\varepsilon,R})
	=\int_{\{0<|x|<R:\,|d'|>\varepsilon\}}\sqrt{1+d'(x)^2}\,dx
	\le 2(1+\varepsilon^{-1})d(R)=o(R)
	\qquad\text{as }R\downarrow 0,
\end{equation}
while  on the complementary set $\{(x,d(x)):0<\vert x\vert<R\}\setminus E_{\varepsilon,R}$, the estimate \eqref{eq:positive-phase-trace} ensures that
\[\vert\vartheta(x,d(x))\vert\le\arctan\varepsilon+\varepsilon_R.\]

Now fix $M\ge 8$, set $R=Mr$, and consider interior evaluation points $Z\in B_{r/2}((0,r))$.
Every point $(x,t)\in B_{r/4}(Z)$ satisfies $\vert x\vert\le 3r/4$ and $t\ge r/4$; since $d(x)=o(\vert x\vert)$, for all sufficiently small $r>0$ we have $B_{r/4}(Z)\subset D_{Mr}$.
Under the dilation $Z\mapsto Z/R$, the scaled domain $R^{-1}D_R$ has boundary length at most $8$ and the scaled point $Z/R$ lies at a distance exceeding $1/(4M)$ from $\partial(R^{-1}D_R)$.
Applying Lemma~\ref{lem:rectifiable-harmonic-measure} to $R^{-1}D_{Mr}$ together with the relative length decay \eqref{eq:constant-bad-slopes} therefore yields
\begin{equation}\label{eq:constant-bad-hm}
	\sup_{Z\in B_{r/2}((0,r))}
	\omega_{D_{Mr}}^Z(E_{\varepsilon,Mr})
	\longrightarrow 0
	\qquad\text{as }r\downarrow 0
\end{equation}
for each fixed $M\ge 8$ and $\varepsilon>0$.

 To bound the harmonic measure of the remaining  boundary $\Gamma_R:=\partial D_R\setminus\{(x,d(x)):|x|<R\}$, we enclose $D_R$ within the rectangle $Q_R:=(-R,R)\times(0,2R)$ and let $b_R$ denote the bounded harmonic function on $Q_R$ satisfying $b_R(x,0)=0$ for $|x|<R$ and $b_R=1$ on the other three edges, except at the two lower corners. These corners lie outside $\overline{D_R}$ since $d(R)>0$.
By the maximum principle  applied on $D_R\subset Q_R$, we have $\omega_{D_R}^Z(\Gamma_R)\le b_R(Z)$ for any $Z\in D_R$. By odd reflection across the open bottom edge, the rescaled function $b_R(R\cdot)$ extends to a harmonic function on $B_1(0)$. This extension vanishes at the origin and satisfies $|b_R(R\cdot)|\le 1$ on $B_1(0)$. On $B_{r/2}((0,r))$, we have $|Z|<3r/2$. We apply the interior gradient estimate \cite[Theorem~2.10]{Ts} with $R=Mr$ and obtain
\[
 \omega_{D_{Mr}}^Z(\Gamma_{Mr})\le b_{Mr}(Z)\le \frac{C|Z|}{Mr}\le \frac{C}{M}
 \qquad\text{for all }Z\in B_{r/2}((0,r)).
\]
On the free surface away from the crest, we have $u_x=-d'u_t\ne0$. Hence $\theta$ and $\vartheta$ extend continuously to this part of the boundary. Thus $\vartheta$ is bounded on $D_R$ and continuous up to $\partial D_R\setminus\{0\}$. In the Jordan domain $D_R$, the origin has zero harmonic measure, so
\[
 \vartheta(Z)=\int_{\partial D_R}\vartheta(\zeta)\,d\omega_{D_R}^Z(\zeta)
 \qquad\text{for all }Z\in D_R.
\]
We now set $R=Mr$ and insert the bounds on the three boundary components of $\partial D_{Mr}$. This gives
\[
 |\vartheta(Z)|
 \le \arctan\varepsilon+\varepsilon_{Mr}
 +C\omega_{D_{Mr}}^Z(E_{\varepsilon,Mr})+\frac{C}{M}
 \qquad\text{for all }Z\in B_{r/2}((0,r)).
\]
Taking the supremum over $Z\in B_{r/2}((0,r))$ and taking the limit first as $r\downarrow 0$ via \eqref{eq:constant-bad-hm}, then as $M\to\infty$, and finally as $\varepsilon\downarrow 0$, we conclude that
\[
\sup_{Z\in B_{r/2}((0,r))}|\vartheta(Z)|
\longrightarrow 0\qquad\text{as }r\downarrow 0.
\]
The standard interior gradient estimate  for harmonic functions on the ball $B_{r/2}((0,r))$ consequently implies that
\[
|\vartheta_x(0,r)|\le \frac{C}{r}\sup_{Z\in B_{r/2}((0,r))}|\vartheta(Z)|=o(r^{-1})
\qquad\text{as }r\downarrow 0.
\]

By the Cauchy--Riemann equation $P_t=-\vartheta_x$ in \eqref{eq:positive-real-system}, this decay translates immediately into $P_t(0,t)=o(t^{-1})$ as $t\downarrow 0$.
Selecting $t_0\in(0,R_0)$ sufficiently small so that $|P_t(0,t)|\le \frac{1}{4t}$ for all $t\in(0,t_0]$ and integrating along the vertical axis over $[t,t_0]$, we arrive at the lower bound
\[
P(0,t)=P(0,t_0)-\int_t^{t_0}P_t(0,s)\,ds
\ge P(0,t_0)+\frac{1}{4}\log\left(\frac{t}{t_0}\right).
\]
Combining this lower bound with the upper bound \eqref{eq:positive-log-upper} along the symmetry axis yields
\[
\frac{1}{4}\log t-C
\le P(0,t)\le\frac{1}{2}\log t+C
\qquad\text{for all }t\in(0,t_0],
\]
which is impossible as $t\downarrow 0$ since $\log t\to -\infty$.
This contradiction rules out the flatness assumption $d(x)=o(|x|)$ and completes the proof.
\end{proof}

\subsection[The Stokes corner and proof of the main theorem]{The Stokes corner and proof of the main theorem}

\begin{theorem}
	\label{thm:positive-stokes}
	Every extreme solitary wave obtained in
	Theorem~\ref{thm:extreme-positive} has a $120^\circ$ crest.
	More precisely,
	\[
	h_*-z_*(X)=\frac{|X|}{\sqrt3}+o(|X|),\qquad X\to0,
	\]
	and the normalized rescalings in
	Theorem~\ref{thm:crest-dichotomy} converge to the Stokes corner flow
	\eqref{eq:normalized-stokes-blowup}.
\end{theorem}
\begin{proof}
	Lemma~\ref{lem:positive-no-flat} excludes
	\eqref{eq:flat-crest-asymptotic}. The conclusions now follow
	from Theorem~\ref{thm:crest-dichotomy}.
\end{proof}
\begin{remark}
	For constant vorticity, $f\equiv c$ in
	Lemma~\ref{lem:positive-no-flat}, and we may take $\varrho\equiv1$.
	Then $A=u_t+ct$ and $E_1=E_2=0$. Thus we may take
	$v_1=v_2=0$, and the proof applies directly to the length and
	angle of the vector $(u_t+ct,u_x)$.
\end{remark}

\begin{proof}[Proof of Theorem~\ref{thm:main}]
Theorem~\ref{thm:extreme-positive} gives the extreme solitary wave with the prescribed far field and a unique stagnation point at the crest.
Theorem~\ref{thm:positive-stokes} gives the stated crest asymptotics.
\end{proof}


\begin{thebibliography}{99}

\bibitem{amickacta}
C. J. Amick, L. E. Fraenkel and J. F. Toland,
On the {Stokes} conjecture for the wave of extreme form,
\emph{Acta Math.} \textbf{148} (1982), 193--214.

\bibitem{amickarma}
C. J. Amick and J. F. Toland,
On solitary water-waves of finite amplitude,
\emph{Arch. Ration. Mech. Anal.} \textbf{76} (1981), 9--95.

\bibitem{ChuWangZhang2026}
J. Chu, Z. Wang and Y. Zhang,
Large-amplitude steady solitary water waves with general vorticity, arXiv:2603.19699v5.

\bibitem{constantinacta}
A. Constantin, W. A. Strauss and E. V\u{a}rv\u{a}ruc\u{a},
Global bifurcation of steady gravity water waves with critical layers,
\emph{Acta Math.} \textbf{217} (2016), 195--262.

\bibitem{csv}
A. Constantin, W. A. Strauss and E. V\u{a}rv\u{a}ruc\u{a},
Large-amplitude steady downstream water waves,
\emph{Comm. Math. Phys.} \textbf{387} (2021), 237--266.

\bibitem{du}
L. Du and C. Yang,
Full-density degenerate stagnation points for water waves with general
vorticity,
arXiv:2608.04280 (2026).

\bibitem{matssiam}
M. Ehrnstr\"om, J. Escher and E. Wahl\'en,
Steady water waves with multiple critical layers,
\emph{SIAM J. Math. Anal.} \textbf{43} (2011), 1436--1456.

\bibitem{Ts}
D. Gilbarg and N. S. Trudinger,
\emph{Elliptic Partial Differential Equations of Second Order},
Classics in Mathematics, Springer-Verlag, Berlin, 2001,
reprint of the 1998 edition.

\bibitem{GW}
M. D. Groves and E. Wahl\'{e}n,
Small-amplitude Stokes and solitary gravity water waves
with an arbitrary distribution of vorticity,
\emph{Phys. D} \textbf{237} (2008), 1530--1538.

\bibitem{swsima}
S. V. Haziot and W. A. Strauss,
Amplitude bounds of steady rotational water waves,
\emph{SIAM J. Math. Anal.} \textbf{58} (2026), 1812--1830.

\bibitem{susannaarma}
S. V. Haziot and M. H. Wheeler,
Large-amplitude steady solitary water waves with constant vorticity,
\emph{Arch. Ration. Mech. Anal.} \textbf{247} (2023),
Paper No.~27, 49 pp.

\bibitem{Hur}
V. M. Hur,
Symmetry of solitary water waves with vorticity,
\emph{Math. Res. Lett.} \textbf{15} (2008), 491--509.

\bibitem{hur08}
V. M. Hur,
Exact solitary water waves with vorticity,
\emph{Arch. Ration. Mech. Anal.} \textbf{188} (2008), 213--244.

\bibitem{Kalaj}
D. Kalaj,
Muckenhoupt weights and {Lindel\"of} theorem for harmonic mappings,
\emph{Adv. Math.} \textbf{280} (2015), 301--321.

\bibitem{KK11}
V. Kozlov and N. Kuznetsov,
Steady free-surface vortical flows parallel to the horizontal bottom,
\emph{Quart. J. Mech. Appl. Math.} \textbf{64} (2011), 371--399.

\bibitem{KKLbounds15}
V. Kozlov, N. Kuznetsov and E. Lokharu,
On bounds and non-existence in the problem of steady waves with vorticity,
\emph{J. Fluid Mech.} \textbf{765} (2015), Paper No.~R1, 13 pp.

\bibitem{KKLBL17}
V. Kozlov, N. Kuznetsov and E. Lokharu,
On the {Benjamin--Lighthill} conjecture for water waves with vorticity,
\emph{J. Fluid Mech.} \textbf{825} (2017), 961--1001.

\bibitem{KL23}
V. Kozlov and E. Lokharu,
Global bifurcation and highest waves on water of finite depth,
\emph{Arch. Ration. Mech. Anal.} \textbf{247} (2023),
Paper No.~98, 30 pp.

\bibitem{LBL24}
E. Lokharu,
A sharp version of the {Benjamin} and {Lighthill} conjecture for steady
waves with vorticity,
\emph{J. Math. Fluid Mech.} \textbf{26} (2024), Paper No.~31, 20 pp.

\bibitem{lww23}
E. Lokharu, E. Wahl\'en and J. Weber,
On the amplitude of steady water waves with favorable constant vorticity,
\emph{J. Math. Fluid Mech.} \textbf{25} (2023), Paper No.~58, 7 pp.

\bibitem{lw26}
E. Lokharu and J. Weber,
An improved upper bound for the {Froude} number of irrotational solitary
water waves,
\emph{J. Fluid Mech.} \textbf{1030} (2026), Paper No.~A30, 12 pp.

\bibitem{pujde}
Y. Pu,
Singularity analysis of a semilinear {Bernoulli}-type free boundary
problem near the stagnation point,
\emph{J. Differential Equations} \textbf{432} (2025),
Paper No.~113208, 38 pp.

\bibitem{spiel}
E. R. Spielvogel,
A variational principle for waves of infinite depth,
\emph{Arch. Ration. Mech. Anal.} \textbf{39} (1970), 189--205.

\bibitem{swarma}
W. A. Strauss and M. H. Wheeler,
Bound on the slope of steady water waves with favorable vorticity,
\emph{Arch. Ration. Mech. Anal.} \textbf{222} (2016), 1555--1580.

\bibitem{TerKrikorov}
A. M. Ter-Krikorov,
The solitary wave on the surface of a turbulent liquid,
\emph{U.S.S.R. Comput. Math. Math. Phys.} \textbf{1} (1962), 1253--1264.

\bibitem{vjde}
E. V\u{a}rv\u{a}ruc\u{a},
On the existence of extreme waves and the {Stokes} conjecture with vorticity,
\emph{J. Differential Equations} \textbf{246} (2009), 4043--4076.

\bibitem{vwacta}
E. V\u{a}rv\u{a}ruc\u{a} and G. S. Weiss,
A geometric approach to generalized {Stokes} conjectures,
\emph{Acta Math.} \textbf{206} (2011), 363--403.

\bibitem{VW}
E. V\u{a}rv\u{a}ruc\u{a} and G. S. Weiss,
The {Stokes} conjecture for waves with vorticity,
\emph{Ann. Inst. H. Poincar\'e C Anal. Non Lin\'eaire}
\textbf{29} (2012), 861--885.

\bibitem{wahlenduke}
E. Wahl\'en and J. Weber,
Large-amplitude steady gravity water waves with general vorticity
and critical layers,
\emph{Duke Math. J.} \textbf{173} (2024), 2197--2258.

\bibitem{wsima}
M. H. Wheeler,
Large-amplitude solitary water waves with vorticity,
\emph{SIAM J. Math. Anal.} \textbf{45} (2013), 2937--2994.

\bibitem{wjfm}
M. H. Wheeler,
The {Froude} number for solitary water waves with vorticity,
\emph{J. Fluid Mech.} \textbf{768} (2015), 91--112.

\end{thebibliography}
\end{document}